\documentclass[11pt,a4paper,twoside]{article}

\newif\ifMarked
\Markedfalse
\newif\ifExternalBib
\ExternalBibfalse

\usepackage[inner=25mm,outer=25mm,top=24mm,bottom=23mm,
headheight=15pt,headsep=6mm,footskip=11mm]{geometry}

\usepackage[T1]{fontenc}
\usepackage[utf8]{inputenc}
\usepackage{lmodern,microtype}
\usepackage{amsmath,amssymb,amsthm,mathtools}
\usepackage{enumitem,needspace,titlesec,fancyhdr,xcolor}
\usepackage[numbers,sort&compress]{natbib}
\usepackage{xurl}

\usepackage{tocloft}

\usepackage[
colorlinks=true,
linkcolor=blue,
citecolor=blue,
urlcolor=blue,
unicode,
bookmarksnumbered=true
]{hyperref}

\hypersetup{
	pdftitle={Mean Action Values and Minimal Periods of Area-Preserving Disk Diffeomorphisms},
	pdfauthor={Meng Li}
}

\AtBeginDocument{%
	\let\OriginalTableOfContents\tableofcontents
	\renewcommand{\tableofcontents}{%
		\begingroup
		\hypersetup{hidelinks}%
		\small
		\OriginalTableOfContents
		\endgroup
	}%
}

\setlist[enumerate]{
	leftmargin=2.35em,
	labelsep=.55em,
	itemsep=3pt,
	topsep=4pt,
	parsep=0pt
}

\allowdisplaybreaks[2]
\AtBeginDocument{%
	\setlength{\abovedisplayskip}{8pt plus 2pt minus 2pt}%
	\setlength{\belowdisplayskip}{8pt plus 2pt minus 2pt}%
	\setlength{\abovedisplayshortskip}{3pt plus 2pt}%
	\setlength{\belowdisplayshortskip}{5pt plus 2pt minus 1pt}%
}

\titleformat{\section}
{\large\bfseries}{\thesection}{.8em}{}

\titleformat{\subsection}
{\normalsize\bfseries}{\thesubsection}{.75em}{}

\titlespacing*{\section}
{0pt}{2.4ex plus .4ex minus .3ex}{1.35ex}

\titlespacing*{\subsection}
{0pt}{2.05ex plus .4ex minus .3ex}{1.05ex}

\DeclareRobustCommand{\Rev}[1]{#1}
\newcommand{\RevColor}{}

\numberwithin{equation}{section}

\newtheoremstyle{diskplain}
{8pt plus 2pt}
{7pt plus 2pt}
{\itshape}
{}
{\bfseries}
{.}
{.55em}
{\thmname{#1}\thmnumber{ \Rev{#2}}\thmnote{ \normalfont(#3)}}

\theoremstyle{diskplain}

\newtheorem{theorem}{Theorem}
\newtheorem{lemma}{Lemma}[section]
\newtheorem{proposition}{Proposition}[section]
\newtheorem{corollary}{Corollary}[section]

\newtheoremstyle{diskremark}
{8pt plus 2pt}
{7pt plus 2pt}
{}
{}
{\bfseries}
{.}
{.55em}
{\thmname{#1}\thmnumber{ \Rev{#2}}\thmnote{ \normalfont(#3)}}

\theoremstyle{diskremark}

\newtheorem{remark}{Remark}[section]

\AddToHook{env/lemma/before}
{\Needspace{4.6\baselineskip}}

\AddToHook{env/proposition/before}
{\Needspace{5.4\baselineskip}}

\AddToHook{env/theorem/before}
{\Needspace{5.6\baselineskip}}

\AddToHook{env/corollary/before}
{\Needspace{5.6\baselineskip}}

\AddToHook{env/remark/before}
{\Needspace{5.5\baselineskip}}

\newcommand{\doi}[1]{\textsc{doi}\,\nolinkurl{#1}}

\renewenvironment{abstract}
{\par\noindent\textbf{Abstract.}\enspace\ignorespaces}
{\par\medskip}

\title{
	\vspace{-1.0em}
	{\LARGE\bfseries
		Mean Action Values and Minimal Periods of\\[5pt]
		Area-Preserving Disk Diffeomorphisms
	}
	\vspace{0.3em}
}

\author{
	MENG LI\textsuperscript{1}\thanks{
		Email: \href{mailto:mengli1@mail.sdu.edu.cn}
		{\texttt{mengli1@mail.sdu.edu.cn}}
	}
	\\[7pt]
\small
\textit{
	\shortstack[c]{
		School of Mathematics, Shandong University,
		Jinan, Shandong,  People's Republic of China
	}
}
}

\date{}

\begin{document}

\maketitle

\begin{abstract}
Let \(F\) be an area-preserving \(C^1\) diffeomorphism of a closed disk of area \(A\). We show that the closure of the mean action spectrum of periodic orbits is an interval. For each integer \(d \ge 1\), let \(I_d\) denote the minimal closed interval containing the boundary mean action and the mean action values of all orbits whose minimal period divides \(d\). Every subinterval of \(I_q\) of length \(A/q\) contains the mean action value of an orbit with minimal period dividing \(q\). For minimal period exactly \(q \ge 2\), the threshold on \(I_{q/\operatorname{rad}(q)}\) is \(Ah(q)/q\), where \(h\) is the Jacobsthal function and \(\operatorname{rad}(q)\) is the product of the distinct prime factors of \(q\). Both thresholds are sharp. We also minimize the number of distinct mean actions of orbits of minimal period \(q\) over all maps and admissible intervals of fixed length avoiding the boundary mean action. If an open interval \(J\) lies between the action values of two fixed points, interior periodic orbits with mean action in \(J\) realize at least \(3|J|Q^2/(\pi^2 A) - O_{A,|J|}(Q\log Q)\) distinct ordered pairs \((\operatorname{per}_F(x), \bar{a}_F(x))\) in \([2, Q] \times J\) as \(Q \to \infty\), and the leading coefficient is sharp.
\end{abstract}



\tableofcontents

\vspace{1em}

\section{Introduction}\label{sec:introduction}

Qu and Xia \cite[Introduction]{QX2024} asked whether two periodic orbits with distinct mean actions always force a third orbit with an intermediate mean action. For area-preserving disk diffeomorphisms, we further determine how many distinct mean action values a prescribed minimal period can realize within a given interval.

Let \(D\) be a smooth oriented closed disk, let \(\omega\) be a smooth positive area form on it, and let \(F:D\to D\) be a \(C^1\) diffeomorphism satisfying \(F^*\omega=\omega\). As in Section~\ref{subsec:disk-area}, take a smooth primitive \(\lambda\) of \(\omega\) and an action function \(a_F\in C^1(D)\), write \(F^0=\mathrm{id}_D\), and set
\[
A=\int_D\omega,\qquad
d\lambda=\omega,\qquad
da_F=\lambda-F^*\lambda,\qquad
a_{F,j}=\sum_{i=0}^{j-1}a_F\circ F^i\quad(j\ge1).
\]
If a smooth arc \(\gamma\) joins a fixed point \(x\) to a fixed point \(y\), then the action difference equals the signed area enclosed by the loop \(\gamma-F\circ\gamma\), counted with multiplicity. Hence
\[
a_F(y)-a_F(x)=\int_\gamma\lambda-\int_{F\circ\gamma}\lambda.
\]
Here the sign convention is opposite to that in \cite[Section~2.4]{DX2021}. For a periodic point \(x\), write its minimal period as \(d=\operatorname{per}_F(x):=\min\{j\ge1:F^j(x)=x\}\). The mean action value of the orbit and the boundary mean action value are defined by
\[
\bar{a}_F(x)=\frac{a_{F,d}(x)}{d},\qquad
\left.\frac{a_{F,j}}{j}\right|_{\partial D}
\xrightarrow[j\to\infty]{C^0}a_\partial(F).
\]
The first mean action value is constant along the orbit. Even when there are no periodic points on the boundary, the boundary averages converge uniformly to a constant, as shown by Lemma \ref{lem:boundary} and the discussion following it. Adding a constant to \(a_F\) shifts both mean action values by the same constant.

\subsection{The mean action spectrum}

For \(q\in\mathbb{N}=\{1,2,\dots\}\), write
\[
S_q(F)=\{\bar{a}_F(x):\operatorname{per}_F(x)=q\},\qquad
E_q(F)=\{\bar{a}_F(x):F^q(x)=x\}=\bigcup_{e\mid q}S_e(F),
\]
\[
P_q(F)=E_q(F)\cup\{a_\partial(F)\},\qquad
I_q(F)=\operatorname{conv}P_q(F)=[\min P_q,\max P_q].
\]
Thus, \(S_q\) corresponds to orbits of minimal period exactly \(q\), while \(E_q\) corresponds to orbits whose minimal period divides \(q\). The periodic mean action spectrum is \(\Sigma(F)=\bigcup_{q\ge1}E_q(F)\), with \(F\) omitted when there is no ambiguity. The superscript \(\mathrm{int}\) means that only interior orbits are considered. Since \(E_q=(a_{F,q}/q)(\operatorname{Fix}(F^q))\) is nonempty and compact (Section~\ref{subsec:disk-iteration}), \(I_q\) is the smallest closed interval containing both \(E_q\) and \(a_\partial(F)\).

For a smooth map \(F\), write \(\mathcal{C}_F=A^{-1}\int_D a_F\omega\). If \(F\) is a rigid rotation near the boundary and \(\mathcal{C}_F > a_\partial(F)\), then Hutchings's Calabi inequality \cite[Theorem~1.2]{Hutchings2016} can be written as
\[
 \sup\Sigma^{\mathrm{int}}(F)\ge\mathcal{C}_F.
\]
Indeed, with the primitive of Section \ref{subsec:disk-area},  the identity \(d\sigma = F^*(\lambda/A) - \lambda/A\) yields \(a_F = C - A\sigma\), where \(C\) is a constant. The spatial and orbit averages transform by the same decreasing affine
map.  Pirnapasov \cite{Pirnapasov2024} removed the assumption of rigid rotation near the boundary.  Bramham and Pirnapasov \cite[Corollaries~1 and~2]{BP2024} further proved that, for every smooth map \(F\),
\[
\inf\Sigma^{\mathrm{int}}(F)\le\mathcal{C}_F\le\sup\Sigma^{\mathrm{int}}(F),\qquad
a_\partial(F)\in\overline{\Sigma^{\mathrm{int}}(F)}.
\]

Motivated by Hutchings's question on the intersection frequencies of Reeb orbits \cite[Question~1.20]{HutchingsReeb2025}, Alizadeh, Cristofaro-Gardiner, Pirnapasov, and Shelukhin (ACGPS) asked in \cite[Question~1.1]{ACGPS2026} whether the closure of the mean action spectrum of zero-flux area-preserving surface maps is an interval. For smooth area-preserving disk maps \(F\) of infinite order with at least two periodic orbits, they proved that \(\overline{\Sigma(F)}\) contains a nondegenerate interval \cite[Theorem~1.3]{ACGPS2026}. When \(A = 1\), it follows from \cite[Theorem~1.4]{ACGPS2026} that one can choose a fixed nondegenerate interval \(I\) and integers \(k, s_0 \ge 1\) such that, for every integer \(s \ge s_0\), the period \(q = k2^s\) satisfies
\[
[a, b] \cap E_q(F) \ne \varnothing \qquad \bigl([a, b] \subseteq I, \; b - a \ge 3/q\bigr).
\]
For unit area, under the convention of \cite[Section~2.3]{ACGPS2026}, we have \(d\sigma = F^*\lambda - \lambda\). Hence \(a_F = C' - \sigma\), where \(C'\) is a constant and the interval length remains unchanged. This conclusion applies to \(E_q\), so the minimal period may be a proper divisor of \(q\).

For prime-power estimates under additional hypotheses, see \cite[Theorems~3.1--3.3]{ACGPS2026}. If a smooth map \(F\) has at least two periodic orbits and satisfies property (P) of \cite[Section~3.4]{ACGPS2026}, the proof of \cite[Theorem~3.10]{ACGPS2026} gives a finer estimate after passing to a fixed iterate \(G = F^d\). For \(A = 1\) and every sufficiently large \(q\), finitely many values in \(E_q(G)\), together with the two endpoints of a fixed nondegenerate interval, have successive gaps at most \(1/q\). With \(a_G = a_{F,d}\), Section~\ref{subsec:disk-iteration} gives
\[
E_q(G) = dE_{dq}(F), \qquad dB := \{dt : t \in B\} \quad (B \subseteq \mathbb{R}).
\]
Bechara Senior, Le Calvez, and Pirnapasov \cite[Introduction]{BLP2026} asked whether the limit \(\lim_{j \to \infty} a_{F,j}(x)/j\), if it exists, must belong to \(\overline{\Sigma(F)}\).  For \(C^1\) area-preserving disk diffeomorphisms without topological horseshoes, Qu, Wang, and Yan (QWY) \cite[Theorems~1.1, 1.4 and 1.5]{QWY} proved, in our notation, that
\[
 \frac{a_{F,j}}{j}  \xrightarrow[j \to \infty]{C^0(D)} a_\infty, \qquad a_\infty(D) = \overline{\Sigma(F)}.
\]
Here \(a_\infty\) is continuous and \(F\)-invariant. Since \(D\) is compact and connected, its image is a compact interval. With the primitive of Section~\ref{subsec:disk-area}, the normalized action \(\sigma\) of QWY satisfies \(a_F = C - A\sigma\) for a constant \(C\).

For a nonempty compact set \(E\subseteq\mathbb{R}\), a nonempty set \(B\subseteq\mathbb{R}\), and \(t\in\mathbb{R}\), write
\[
\operatorname{gap}(E)
=\sup\bigl(\{b-a:a,b\in E,\ a<b,\ (a,b)\cap E=\varnothing\}\cup\{0\}\bigr),
\]
\[
\operatorname{dist}(t,B)=\inf_{b\in B}|t-b|.
\]
Unless otherwise specified, \(J\) denotes a nonempty interval of length \(|J|\), with either endpoint included or omitted.

\begin{theorem}[Gaps and the mean action spectrum]\label{thm:disk-gap}
For every \(q\ge1\), if \(J\subseteq I_q\) and \(|J|\ge A/q\), then
\begin{equation}\label{eq:disk-gap-existence}
	J\cap E_q\ne\varnothing.
\end{equation}
In particular,
\begin{equation}\label{eq:disk-gaps}
	\operatorname{gap}(E_q)<\frac Aq,\qquad
	\operatorname{gap}(P_q)<\frac Aq .
\end{equation}
For each fixed \(q\), the constant \(1\) in both upper bounds is optimal. The closure \(\overline{\Sigma(F)}\) is a compact interval containing \(a_\partial(F)\), allowed to degenerate to a single point.	
\end{theorem}

Theorem~\ref{thm:disk-gap} answers the disk case of \cite[Question~1.1]{ACGPS2026} and extends the QWY conclusion that the closure of the spectrum is an interval to maps with topological horseshoes. We do not assert here that \(a_{F,j}/j\) converges uniformly on \(D\).

In \eqref{eq:disk-gap-existence}, \(I_q\) may vary with \(q\). Set \(A = 1\), and take a compact subinterval \(K\) inside the fixed interval \(I\) given by \cite[Theorem~1.4]{ACGPS2026}. When \(q_0 = k2^s\) is sufficiently large, both components of \(I \setminus K\) have length greater than \(3/q_0\), so each contains a closed subinterval of length \(3/q_0\), and hence contains a value in \(E_{q_0}\). Therefore, for every multiple \(q\) of \(q_0\),
\[
K \subseteq I_{q_0} \subseteq I_q,
\]
and \eqref{eq:disk-gap-existence} yields a length threshold of \(1/q\) on \(K\).

\subsection{Prescribing the minimal period}

To select values of \(S_q\) from \(E_q\), we use winding numbers coprime to \(q\) (Lemma~\ref{lem:disk-coprime}). Write \(\gcd\) for the greatest common divisor. For integers \(q\ge1\) and \(H\ge0\), define
\[
Z_q=\{k\in\mathbb{Z}:\gcd(k,q)=1\},\qquad
C_q(H)=\min_{r\in\mathbb{Z}}\#\bigl((r,r+H]\cap Z_q\bigr).
\]
Here \(\#\) denotes the number of distinct elements, allowed to take the value \(+\infty\). Thus \(C_q(H)\) is the minimum number of integers coprime to \(q\) among \(H\) consecutive integers. Define the Jacobsthal function by \(h(q)=\min\{H\ge1:C_q(H)\ge1\}\). Set
\[
\operatorname{rad}(q)=\prod_{p\mid q}p,\qquad
m_q=\frac{q}{\operatorname{rad}(q)},\qquad
\delta_q=\frac{Ah(q)}{q},
\]
where \(p\) ranges over all distinct prime divisors of \(q\), with \(\operatorname{rad}(1)=1\). Let \(\nu(q)\) denote the number of these prime divisors, and let \(\phi(q)=\#(Z_q\cap[1,q])\) be Euler’s totient function. As shown in Section~\ref{subsec:disk-exact},
\[
\{x : \operatorname{per}_{F^{m_q}}(x) = \operatorname{rad}(q)\} = \{x : \operatorname{per}_F(x) = q\}.
\]

\begin{theorem}[Prescribed minimal period and sharp bounds]\label{thm:disk-exact}
Let \(q\ge2\) and \(J\subseteq I_{m_q}\). Then
\begin{align}
&	J \cap S_q \ne \varnothing \qquad (|J| \ge \delta_q),
\label{eq:disk-exact-hit}\\
	\#(J\cap S_q)&\ge\#(J\cap S_q^{\mathrm{int}})
	\ge\frac{|J|}{A}\phi(q)-2^{\nu(q)+1}.\label{eq:disk-exact-count}
\end{align}
If \(a_\partial(F)\notin J\), then
\begin{equation}\label{eq:disk-exact-block}
	{\#(J\cap S_q)\ge C_q\!\left(\left\lfloor\frac{q|J|}{A}\right\rfloor\right).}
\end{equation}
Here \(\lfloor\cdot\rfloor\) is the floor function. For any \(A,L>0\),
\begin{equation}\label{eq:disk-minimum}
	\min_{\substack{F,\ J\subseteq I_{m_q}(F)\\ |J|=L,\ a_\partial(F)\notin J}}
	\#\bigl(J\cap S_q(F)\bigr)
	= C_q\!\left(\left\lfloor\frac{qL}{A}\right\rfloor\right).
\end{equation}	
Here \(F\) ranges over area-preserving \(C^1\) diffeomorphisms of a disk of area \(A\). This minimum can be attained by a smooth radial twist map and an interval \(J\subseteq I_1(F)\).

For fixed \(q\), both the threshold \(\delta_q\) in \eqref{eq:disk-exact-hit} and the leading coefficient in \eqref{eq:disk-exact-count} are optimal. More precisely, there do not exist \(c>1\) and a finite constant \(B_q\ge0\) depending only on \(q\) such that
\[
\#(J\cap S_q^{\mathrm{int}})
\ge c\frac{|J|}{A}\phi(q)-B_q
\]
holds for all such \(F\) and all \(J\subseteq I_{m_q}(F)\).
\end{theorem}

The orbits in \eqref{eq:disk-exact-hit} may lie on the boundary. To count the distinct mean action values of interior periodic orbits in \eqref{eq:disk-exact-count}, we apply the inclusion-exclusion principle separately on the two sides of \(a_\partial(F)\).  Each side introduces an error of at most \(1\) for each square-free divisor of \(q\), so the total error is at most \(2\cdot2^{\nu(q)}\) (Section~\ref{sec:disk-periods}).

For example, \(\{2,3,4\}\cap Z_6=\varnothing\), so \(C_6(3)=0\). By \eqref{eq:disk-minimum}, there exist a radial twist map and an interval \(J\subseteq I_1\) with \(|J|=A/2\) and \(J\cap S_6=\varnothing\). However, \(I_1\subseteq I_6\), and after dividing \(J\) into three equal parts, each has length \(A/6\). By \eqref{eq:disk-gap-existence}, the interior of each part meets \(E_6\).

\begin{remark}[Prime-power case]\label{rem:disk-prime-powers}
If \(q = p^r\), where \(p\) is a prime and \(r \ge 1\), then \(h(q) = 2\) and \(m_q = q/p\). On \(I_{q/p}\), the optimal threshold is \(2A/q\). On \(I_q\), we have the sufficient condition
\[
J \cap S_q \ne \varnothing \qquad (J \subseteq I_q, \; |J| \ge 4A/q).
\]
\end{remark}

\subsection{Approximation and counting in a fixed interval}

Combining Theorem~\ref{thm:disk-exact} with Iwaniec's estimate \(h(q)=O(\log^2(2q))\) \cite[Corollary, p.~226]{Iwaniec1978} yields the following corollary.

\begin{corollary}[Approximation and counting]\label{cor:disk-approx}
Let \(u<v\) be the mean actions of two periodic orbits with minimal periods \(d_1,d_2\), respectively, and write \(m=\operatorname{lcm}(d_1,d_2)\) for their least common multiple. For sufficiently large \(q\) satisfying \(m\operatorname{rad}(m)\mid q\),
\begin{equation}\label{eq:disk-approx-intro}
	\sup_{t\in[u,v]}\operatorname{dist}(t,S_q)
	\le\delta_q=O\!\left(\frac{A\log^2(2q)}q\right).
\end{equation}
For any nonempty open interval \(J\subseteq(u,v)\), \begin{equation}\label{eq:disk-approx-count-intro}
	\liminf_{\substack{q\to\infty\\m\operatorname{rad}(m)\mid q}}
	\frac{\#(J\cap S_q)}{\phi(q)}\ge\frac{|J|}{A}.
\end{equation}	
If both endpoints are realized by fixed points, then one may take \(m=1\), and \(q\) may run over all sufficiently large positive integers.
\end{corollary}

Comparing the exponents of each prime factor shows that \(m\operatorname{rad}(m) \mid q\) is equivalent to \(m \mid m_q\). In this case, Theorem~\ref{thm:disk-exact} applies to \([u, v]\), because
\[
\{u, v\} \subseteq E_m \subseteq E_{m_q}, \qquad [u, v] \subseteq I_m \subseteq I_{m_q}.
\]
In particular, if \(\overline{\Sigma(F)}\) is nondegenerate, then for every \(N\ge1\),
\[
\overline{\bigcup_{q>N}S_q^{\mathrm{int}}(F)}
=\overline{\Sigma(F)}.
\]
Indeed, any open interval \(U\) meeting the nondegenerate compact interval \(\overline{\Sigma(F)}\) contains two values \(u<v\) in \(\Sigma(F)\). Choose a nonempty open interval \(J\subseteq(u,v)\) not containing \(a_\partial(F)\). Take \(m\) as in Corollary~\ref{cor:disk-approx}. When \(q>N\) is a sufficiently large multiple of \(m\operatorname{rad}(m)\), \eqref{eq:disk-approx-count-intro} and Lemma~\ref{lem:boundary} give
\[
\varnothing\neq J\cap S_q=J\cap S_q^{\mathrm{int}}\subseteq U.
\]
This extends the density result of QWY \cite[Theorem~1.5]{QWY} to the general case where the closure of the spectrum is nondegenerate. This qualitative conclusion can also be obtained directly from Theorem~\ref{thm:disk-gap} and \cite[Lemma~8.3 and the discussion following it]{QWY}, because the mean action values of orbits with minimal period at most \(N\) form a finite set, and the boundary contributes at most one value.

Franks \cite[Theorem~4.4]{Franks1996} proved that an open-annulus homeomorphism preserving finite area has infinitely many periodic points whenever it has one periodic point. Liu, Wang, and Yan \cite[Theorem~1]{LWY2023} proved that if a homeomorphism of an open or closed annulus preserves finite area, is isotopic to the identity, and has periodic points, then the number of interior periodic orbits with minimal period at most \(Q\) has a quadratic lower bound in \(Q\).

For an open interval \(J\) and an integer \(Q\ge2\), write
\begin{equation}\label{eq:disk-TN-intro}
	T_J(F)=\{e\in\mathbb N:S_e^{\mathrm{int}}(F)\cap J\ne\varnothing\},\qquad
	N_J(F;Q)=\sum_{e=2}^Q\#\bigl(S_e^{\mathrm{int}}(F)\cap J\bigr).
\end{equation}
Thus \(T_J(F)\) records the minimal periods of interior orbits whose mean action values lie in \(J\). \(N_J(F; Q)\) counts the distinct ordered pairs \((e, \bar{a}_F(x))\) realized by interior periodic points \(x\) satisfying \(2 \le e = \operatorname{per}_F(x) \le Q\) and \(\bar{a}_F(x) \in J\), with multiple orbits realizing the same pair counted only once.

\begin{corollary}[Lower density and cumulative count]\label{cor:disk-density-count}
	Let \(m\in\mathbb{N}\) and let \(J\subseteq I_m(F)\) be a nonempty open interval, with \(L=|J|\).
	
	\begin{enumerate}[label=\textup{(\roman*)}]
		\item There exists an integer \(n_0\ge2\) such that
		\[
		\{n\in\mathbb{N}:n\ge n_0\}
		\subseteq\{e/\gcd(e,m):e\in T_J(F)\}.
		\]
Here \(n=e/\gcd(e,m)\) is the minimal period of the orbit under \(F^m\). Distinct \(n\) correspond to distinct \(e\), and \(e\le mn\), hence
		\begin{equation}\label{eq:disk-density-intro}
			\begin{aligned}
				\#\bigl(T_J(F)\cap[1,Q]\bigr)\ge\lfloor Q/m\rfloor-n_0+1
				\,\,(Q\ge mn_0),\quad
				\liminf_{Q\to\infty}\frac{\#\bigl(T_J(F)\cap[1,Q]\bigr)}{Q}
				\ge\frac1m .
			\end{aligned}
		\end{equation}
For each \(m\), one can choose a smooth map \(F\) and an open interval \(J\subseteq I_m(F)\) such that the lower density in \eqref{eq:disk-density-intro} equals \(1/m\). When \(m=1\), \(\mathbb{N}\setminus T_J(F)\) is finite.

		\item As \(Q\to\infty\),
		\begin{equation}\label{eq:disk-cumulative-intro}
			N_J(F;Q)\ge\frac{3L}{\pi^2 Am}Q^2-O_{A,L,m}(Q\log Q).
		\end{equation}
		The implicit constant depends only on \(A,L,m\) and is independent of \(F\) and the position of \(J\). When \(m=1\), for fixed \(A,L>0\),
	\begin{equation}\label{eq:disk-optimal-count-intro}
		\inf_{\substack{F,\ J\subseteq I_1(F)\\ |J|=L,\ {J \text{open}}}}
		\liminf_{Q\to\infty}\frac{N_J(F;Q)}{Q^2}
		=\frac{3L}{\pi^2 A},
	\end{equation}
	where \(F\) ranges over the same class as in Theorem~\ref{thm:disk-exact}. If \(J\) is further required to lie between the action values of two fixed points, this infimum remains unchanged.
	\end{enumerate}
\end{corollary}

Optimal examples for \eqref{eq:disk-density-intro} and \eqref{eq:disk-optimal-count-intro} are given in Section~\ref{subsec:disk-density}. When \(m > 1\), we do not claim that the leading coefficient in \eqref{eq:disk-cumulative-intro} is optimal.

Section~\ref{sec:disk-boundary} discusses boundary actions and winding numbers. Sections~\ref{sec:disk-family} and~\ref{sec:disk-selection} construct the generating family and select action values. Section~\ref{sec:disk-periods} establishes the relation between winding numbers and minimal periods. Section~\ref{sec:disk-spectrum} proves the main results. Section~\ref{sec:limits} characterizes the period sequences that guarantee Hausdorff convergence and examines optimality for a fixed real-analytic twist map.

\section{Boundary mean action and factorization of area-preserving maps}
\label{sec:disk-boundary}
\subsection{Area coordinates and lifts of the boundary map}
\label{subsec:disk-area}

Continuing with \((D, \omega)\) from Section~\ref{sec:introduction}, let \(g : D \to D\) be an arbitrary area-preserving \(C^1\) diffeomorphism. Section~\ref{sec:disk-periods} will apply the following construction to positive and negative iterates. Set
\[
A=\int_D\omega,\qquad R=\sqrt{A/\pi},\qquad
D_R=\{z\in\mathbb{R}^2:|z|\le R\}.
\]
Choose an orientation-preserving diffeomorphism \(\psi:D\to D_R\). Then \(\psi^*(dx\wedge dy)\) and \(\omega\) are positive area forms on \(D\) with the same total area \(A\). By the oriented case of the Moser theorem for manifolds with boundary \cite[Theorem~7]{BMPR}, there exists a diffeomorphism \(\Phi:D\to D\) such that
\[
\Psi^*(dx\wedge dy)=\omega,\qquad \Psi:=\psi\circ\Phi.
\]
Below, \(D\) is identified with \(D_R\) via \(\Psi\), and \(g\) again denotes \(\Psi\circ g\circ\Psi^{-1}\). For \(\psi_R(z) = z/R\), the standard and normalized area forms on the unit disk satisfy
\[
\psi_R^*(dx \wedge dy) = R^{-2}\omega, \qquad \psi_R^*(\pi^{-1}dx \wedge dy) = A^{-1}\omega.
\]
Their total areas are \(\pi\) and \(1\), respectively. Thus results on the unit disk apply after rescaling accordingly.

Let \(e(\theta)=(\cos 2\pi\theta,\sin 2\pi\theta)\). For \(z=re(\theta)\neq0\), take the angular coordinate \(\theta\in\mathbb{T}=\mathbb{R}/\mathbb{Z}\) measured in turns and the area coordinate \(I=\pi r^2\in(0,A]\). Then
\[
\omega=dx\wedge dy=dI\wedge d\theta,\qquad
\lambda=\tfrac12(x\,dy-y\,dx)=I\,d\theta,\qquad
d\lambda=\omega.
\]
The Cartesian expression shows that \(\lambda\) extends smoothly to the origin. By \cite[Section~3.1]{Joly},  with
the opposite sign convention, we may choose  \(a_g\in C^1(D)\) satisfying \(da_g=\lambda-g^*\lambda\). For \(j\ge1\), write
\[
a_{g,j}:=\sum_{i=0}^{j-1}a_g\circ g^i,\qquad
da_{g,j}=\sum_{i=0}^{j-1}\bigl((g^i)^*\lambda-(g^{i+1})^*\lambda\bigr)
=\lambda-(g^j)^*\lambda.
\]
Hence we adopt the convention \(a_{g^j} = a_{g,j}\). If \(g^j(x) = x\), denote \(d = \operatorname{per}_g(x)\), so that \(j = \ell d\). Grouping into \(\ell\) periods yields
\[
a_{g,j}(x)=\ell a_{g,d}(x),\qquad
\bar{a}_g(x)=\frac{a_{g,d}(x)}d=\frac{a_{g,j}(x)}{j}.
\]
Let \(\iota(s)=Re(s)\), \(s\in\mathbb{R}\). Since \(g\) preserves the boundary orientation, \(g|_{\partial D}\) has a strictly increasing \(C^1\) lift \(f:\mathbb{R}\to\mathbb{R}\) satisfying
\[
\iota\circ f=g\circ\iota,\qquad f(s+1)=f(s)+1.
\]
Any two lifts differ by an integer constant. By \citep[Proposition~1.1]{Lanford1987}, the translation number \(\rho(f)\) is independent of \(s\). We have
\begin{equation}\label{rho}
	\rho(f)=\lim_{j\to\infty}\frac{f^j(s)-s}{j},\qquad
	\bigl|f^j(s)-s-j\rho(f)\bigr|<1
	\qquad(s\in\mathbb{R},\ j\in\mathbb{Z}).
\end{equation}
Indeed, for \(j > 0\), the function \(u_j(s) = f^j(s) - s\) is \(1\)-periodic, and \(0 < f^j(t) - f^j(s) < 1\) whenever \(s < t < s + 1\), so the oscillation of \(u_j\) is strictly less than \(1\). Summing along the orbit of \(f^j\) yields
\[
\min u_j \le \lim_{k \to \infty} \frac{f^{jk}(s) - s}{k} = j\rho(f) \le \max u_j.
\]
This gives the estimate for \(j > 0\). Replacing \(s\) by \(f^{-j}(s)\) gives the case of negative integers, and the case \(j = 0\) holds trivially.
Since \((f+\nu)^j(s)=f^j(s)+j\nu\) for \(\nu\in\mathbb{Z}\), \eqref{rho} gives
\[
\rho(f^n)=n\rho(f),\qquad
\rho(f+\nu)=\rho(f)+\nu
\qquad(n,\nu\in\mathbb{Z}).
\]
Thus \(\rho(f)\bmod 1\) depends only on the boundary map and is called its rotation number.

\begin{lemma}\label{lem:boundary}	 
For the primitive \(\lambda\) above, there exists a constant \(b\) such that
\[
\max_{x\in\partial D}\left|\frac{a_{g,j}(x)}{j}-b\right|<\frac{A}{j}
\qquad (j\ge 1).
\]
Write \(a_\partial(g)=b\). The mean action of every boundary periodic point equals \(b\).	 
\end{lemma}
	
\begin{proof}
Since \(\iota^*\lambda=A\,ds\) and \(g\circ\iota=\iota\circ f\), we have
\[
d(a_g\circ\iota)
=\iota^*\lambda-(g\circ\iota)^*\lambda
=A\bigl(1-f'(s)\bigr)\,ds.
\]
Therefore, there exists a constant \(B\) such that \(a_g(\iota(s)) = B - A(f(s) - s)\). Summing along the orbit yields
\begin{equation}\label{eq:disk-boundary}
	\frac{a_{g,j}(\iota(s))}{j}
	=B-A\frac{f^j(s)-s}{j}
	\xrightarrow[j\to\infty]{}
	b:=B-A\rho(f).
\end{equation}
By \eqref{rho} and continuity,
\[
\max_{x\in\partial D}\left|\frac{a_{g,j}(x)}{j}-b\right|
=\frac{A}{j}\max_{0\le s\le1}\bigl|f^j(s)-s-j\rho(f)\bigr|
<\frac{A}{j}.
\]
If \(x\in\partial D\) has period \(d\), taking \(j=\ell d\) in \eqref{eq:disk-boundary} gives \(\bar{a}_g(x)=b\).
\end{proof}

Fixing \(a_g\), it follows from \eqref{eq:disk-boundary} that
\[
f \mapsto f + \nu : \quad (B, \rho(f)) \mapsto (B + A\nu, \rho(f) + \nu).
\]
Hence \(b = B - A\rho(f)\) is independent of the choice of the lift. Since \(D\) is simply connected, any other primitive form can be written as \(\lambda' = \lambda + du\), where \(u \in C^\infty(D)\). Setting \(a'_g = a_g + u - u \circ g\), we obtain
\[
a'_{g,j} - a_{g,j} = \sum_{i=0}^{j-1} (u \circ g^i - u \circ g^{i+1}) = u - u \circ g^j.
\]
When \(g^j(x) = x\), this difference vanishes, and its absolute value on \(D\) is bounded by \(2\|u\|_\infty\). Consequently, both the periodic mean action value and the boundary limit remain invariant. Under the same convention, for iterations and inverse maps, we have
\[
a_{g^q, j} = a_{g, qj}, \qquad a_\partial(g^q) = q a_\partial(g) \qquad (q \ge 1),
\]
\[
a_{g^{-1}} = -a_g \circ g^{-1}, \qquad a_\partial(g^{-1}) = -B - A\rho(f^{-1}) = -b.
\]

Denote \(\operatorname{Fix}(g) = \{x \in D : g(x) = x\}\) and \(D^+(f) = \max_{s \in [0,1]}(f(s) - s)\).
 By \cite[Proposition~1.2(3)]{Lanford1987}, for every \(k \in \mathbb{Z}\), we have
\begin{equation}\label{eq:disk-integer}
	k>\rho(f)
	\iff f(s)-s<k\quad(\forall s\in\mathbb{R})
	\iff k>D^+(f).
\end{equation}
\[
\rho(f) = k \iff \exists s \in \mathbb{R} : f(s) = s + k.
\]
In particular,
\[
\operatorname{Fix}(g) \cap \partial D \ne \varnothing \iff \rho(f) \in \mathbb{Z}.
\]

\subsection{Area-preserving isotopies and winding numbers of fixed points}
\label{subsec:disk-isotopy}	

Let \(p \in \operatorname{Fix}(g) \cap \operatorname{int} D\). By the isotopy extension theorem of Michor and Vizman \cite[p.~221, Theorem~(3)]{MV} (with \(n = 1\)), there exists a compactly supported symplectic isotopy on \(\operatorname{int} D\) mapping \(0\) to \(p\). Extending it to the boundary by the identity map yields a smooth diffeomorphism \(L : D \to D\) satisfying
\[
L(0) = p, \quad L^*\omega = \omega, \quad L = \mathrm{id} \text{ near } \partial D.
\]
Set \(g' = L^{-1} \circ g \circ L\). Then \(g'(0) = 0\) and \(g'|_{\partial D} = g|_{\partial D}\). Taking \(u = -a_L\), we have \(L^*\lambda = \lambda + du\). Since \(g \circ L = L \circ g'\), it follows that
\[
d(a_g \circ L) = L^*\lambda - (g')^*L^*\lambda = \lambda - (g')^*\lambda + du - d(u \circ g'),
\]
hence we may take
\begin{equation}\label{eq:disk-conjugacy}
	a_{g'}=a_g\circ L-u+u\circ g', \qquad a_{g',j}=a_{g,j}\circ L-u+u\circ(g')^j .
\end{equation}
When \((g')^j(x) = x\), the correction terms in \eqref{eq:disk-conjugacy} cancel. On the boundary, \(u\) is constant, so both terms also cancel. Therefore, the conjugation relations yield
\[
(\operatorname{per}_{g'}(x), \bar{a}_{g'}(x)) = (\operatorname{per}_g(Lx), \bar{a}_g(Lx)), \qquad a_\partial(g') = a_\partial(g).
\]
Thus, we may assume \(p = 0\) and still use the boundary lift \(f\).

By path-connectedness in the \(C^1\) topology \cite[Section~1.1]{LC23} and the method for fixing the origin in \cite[Lemma~2.4]{QWY}, one can take an area-preserving isotopy \(v_t\) from \(\mathrm{id}\) to \(g\) that is continuous in the \(C^1\) topology and fixes the origin throughout.  Lifting its boundary restriction by \cite[Proposition~1.30]{Hatcher} yields \(V_t : \mathbb{R} \to \mathbb{R}\) satisfying
\[
V_0 = \mathrm{id}, \qquad \iota \circ V_t = v_t \circ \iota, \qquad V_1 = f + \nu, \quad \nu \in \mathbb{Z}.
\]
Let \(R_\alpha\) denote rotation about the origin counterclockwise by \(\alpha\) turns. Since \(R_{-\nu} = \mathrm{id}\), the following correction keeps both endpoints unchanged and makes the boundary lift of the endpoint equal to \(f\). Set
\[
h_t = R_{-\nu t} \circ v_t, \qquad h_0 = \mathrm{id}, \qquad h_1 = g, \qquad h_t(\iota(s)) = \iota(V_t(s) - \nu t).
\]

By the path-connectedness of the area-preserving diffeomorphism group in the \(C^1\) topology \cite[Section~1.1, p.~837]{LC23}, there exists an area-preserving isotopy from the identity to \(g\). Since \(g(0)=0\), by \cite[Lemma~2.4]{QWY} one may choose this isotopy \((v_t)_{0\le t\le1}\) so that it fixes \(0\) for every \(0\le t\le1\). By \cite[Proposition~1.30]{Hatcher}, the boundary lift starting from the identity satisfies
\[
V_0=\mathrm{id},\qquad \iota\circ V_t=v_t\circ\iota,\qquad
V_1=f+\nu,\quad \nu\in\mathbb{Z}.
\]
To make the endpoint boundary lift equal to \(f\), write \(R_\alpha\) for counterclockwise rotation by \(\alpha\) turns. Since \(R_{-\nu}=\mathrm{id}\), one may modify the isotopy without changing its endpoint maps as follows:
\[
h_t=R_{-\nu t}\circ v_t,\qquad
h_0=\mathrm{id},\qquad h_1=g,\qquad h_t(\iota(s))=\iota\bigl(V_t(s)-\nu t\bigr).
\]

Take a sufficiently fine partition \(0=s_0<\cdots<s_N=1\), \(N\ge2\), and set \(g_i=h_{s_i}\circ h_{s_{i-1}}^{-1}\). Then
\begin{equation}\label{eq:disk-factors}
	g=g_N\circ\cdots\circ g_1,\qquad g_i(0)=0,\qquad g_i^*\omega=\omega,
	\qquad \varepsilon_i:=\|Dg_i-\mathrm{Id}\|_\infty<\tfrac14 .
\end{equation}
Here \(\|\cdot\|_\infty\) denotes the supremum of the Euclidean operator norm. For \(y=h_{s_{i-1}}(x)\),
\[
Dg_i(y)-\mathrm{Id}
=\bigl(Dh_{s_i}(x)-Dh_{s_{i-1}}(x)\bigr)\bigl(Dh_{s_{i-1}}(x)\bigr)^{-1}.
\]
By compactness, \(M := \max_{t,x} \|(Dh_t(x))^{-1}\| < \infty\). Moreover, by the uniform continuity of \(t \mapsto Dh_t\) with respect to the sup norm, we obtain
\[
\max_i \varepsilon_i \le M \max_i \|Dh_{s_i} - Dh_{s_{i-1}}\|_\infty \to 0 \qquad (\max_i(s_i - s_{i-1}) \to 0).
\]
For \(D^* = D \setminus \{0\}\), take the covering projection \(\pi_D : \widetilde{D} \to D^*\) and a generator \(T\) of the deck transformation group, namely
\[
\widetilde{D} = \mathbb{R} \times (0, A], \qquad \pi_D(\theta, I) = \sqrt{I/\pi}\, e(\theta), \qquad T(\theta, I) = (\theta + 1, I).
\]
The boundary \(I = 0\) is adjoined in Section \ref{subsec:disk-step} to record the direction at the origin. Since \(h_t(D^*) = D^*\), by \cite[Proposition~1.30]{Hatcher} there exists a unique lift satisfying
\[
\widetilde{h}_0 = \mathrm{id}_{\widetilde{D}}, \qquad \pi_D \circ \widetilde{h}_t = h_t \circ \pi_D.
\]
Lifting the path \(s \mapsto h_s(z)\) (\(0 \le s \le t\)) yields a bijection from \(\pi_D^{-1}(z)\) to \(\pi_D^{-1}(h_t(z))\), whose inverse is obtained by lifting the reverse path \cite[Proposition~1.30]{Hatcher}. Hence \(\tilde{h}_t\) is bijective. Taking sufficiently small covering coordinate neighborhoods \(U, V\) such that \(\tilde{h}_t(U) \subset V\), we have \(\tilde{h}_t|_U = (\pi_D|_V)^{-1} \circ h_t \circ (\pi_D|_U)\). Therefore \(\tilde{h}_t\) is a \(C^1\) diffeomorphism. By the uniqueness of the lift,
\[
\widetilde{h}_t T = T\widetilde{h}_t, \qquad \widetilde{h}_t(\theta, A) = (V_t(\theta) - \nu t, A).
\]
In particular, \(\widetilde{g}:=\widetilde{h}_1\) satisfies
\[
\pi_D\circ\widetilde{g}=g\circ\pi_D,\qquad
\widetilde{g}(\theta,A)=(f(\theta),A).
\]

Since the covering space is connected, these two conditions determine \(\widetilde{g}\) uniquely \cite[Proposition~1.34, p.~62]{Hatcher}. Set
\[
\widetilde{g}_i=\widetilde{h}_{s_i}\circ\widetilde{h}_{s_{i-1}}^{-1}\qquad(1\le i\le N).
\]
Then
\[
\pi_D\circ\widetilde{g}_i=g_i\circ\pi_D,\qquad
\widetilde{g}_i\circ T=T\circ\widetilde{g}_i,\qquad
\widetilde{g}_N\circ\cdots\circ\widetilde{g}_1=\widetilde{g}.
\]
For \(z\in\operatorname{Fix}(g)\cap D^*\) and \(\widetilde{z}\in\pi_D^{-1}(z)\), define \(k\in\mathbb{Z}\) by
\begin{equation}\label{eq:disk-winding}
	\widetilde{g}(\widetilde{z})=T^k\widetilde{z} .
\end{equation}
Then \(k\) is the winding number of the closed curve \(t\mapsto h_t(z)\) about \(0\), positive in the counterclockwise direction. Since \(\widetilde{g}T=T\widetilde{g}\), it is independent of the choice of \(\widetilde{z}\). If \(f\) is replaced by \(f + \nu\), where \(\nu \in \mathbb{Z}\), then
\[
(\widetilde{g}, k, \rho(f)) \mapsto (T^\nu\widetilde{g}, k + \nu, \rho(f) + \nu).
\]
If \(z = \iota(s)\) is a boundary fixed point, then \(f(s) = s + k\), so \(k = \rho(f)\).

\begin{lemma}\label{lem:disk-coprime}
	Let \(G\) be an area-preserving \(C^1\) diffeomorphism fixing the origin, and let \(f_0\) be its boundary lift. Set \(g = G^n\) and \(f = f_0^n\), where \(n \ge 1\). If \(z \in \operatorname{Fix}(g) \cap D^*\) has winding number \(k\) defined by \eqref{eq:disk-winding} and \(\gcd(k, n) = 1\), then \(\operatorname{per}_G(z) = n\).
\end{lemma}

\begin{proof}
	For the lift \(\widetilde{G}\) determined by \(f_0\), uniqueness gives \(\widetilde{g}=\widetilde{G}^n\). Let \(d=\operatorname{per}_G(z)\) and write \(n=md\). Then \(\widetilde{G}^d\widetilde{z}=T^w\widetilde{z}\) for some \(w\in\mathbb{Z}\). Since \(\widetilde{G}T=T\widetilde{G}\),
	\[
	T^k\widetilde{z}=(\widetilde{G}^d)^m(\widetilde{z})=T^{mw}\widetilde{z}.
	\]
Thus \(k = mw\) and \(m \mid \gcd(k,n)\). If \(\gcd(k,n) = 1\), then \(m = 1\), hence \(d = n\).
\end{proof}

\section{Generating families and action values of fixed points}
\label{sec:disk-family}
	
Fix the decomposition \eqref{eq:disk-factors} and the lifts \(\widetilde{g}_i\), \(1\le i \le N\), chosen in Section \ref{subsec:disk-isotopy}. Denote
\[
a = a_g(0), \qquad b = a_\partial(g), \qquad \rho = \rho(f), \qquad B = b + A\rho.
\]
In this section we construct the generating family \(S\), where \(P\) is the area coordinate of the endpoint. For each \(k \in \mathbb{Z}\), the interior critical points of \(S - kP\) are in one-to-one correspondence with the nonzero interior fixed points of \(g\) with winding number \(k\).
		
\subsection{Generating functions in area coordinates}
\label{subsec:disk-step}
	
Let \(H_0=\mathrm{id}\) and \(H_i=g_i\circ H_{i-1}\), \(1\le i\le N\). For each \(i\), choose \(a^{(i)}\) satisfying \(da^{(i)} = \lambda - g_i^*\lambda\). Since
\[
d\left(\sum_{i=1}^N a^{(i)}\circ H_{i-1}\right)
=\sum_{i=1}^N\bigl(H_{i-1}^*\lambda-H_i^*\lambda\bigr)
=da_g,
\]
we may adjust one additive constant so that, for any \(x_0\in D\),
\begin{equation}\label{eq:disk-action-sum}
a_g(x_0)=\sum_{i=1}^N a^{(i)}(x_{i-1}),\qquad x_i=H_i(x_0), \qquad (0\le i\le N).
\end{equation}
When \(0 < I \le A\), write the lift of the \(i\)-th factor as
\[
\widetilde{g}_i(\theta,I)=(\Theta_i(\theta,I),\mathcal{J}_i(\theta,I)),\qquad
\mathcal{J}_i(\theta,I)=\pi|g_i(re(\theta))|^2,\qquad I=\pi r^2.
\]
Each \(g_i\) is orientation-preserving and fixes the origin. Scaling the disk to the unit disk and changing the radial coordinate to \(I = \pi r^2\), it follows from \cite[Lemma~2.10(i) and its proof]{ABHS} that each \(\tilde{g}_i\) extends uniquely to a homeomorphism on \(\mathbb{R} \times [0, A]\). When \(I = 0\),
\[
\mathcal{J}_i(\theta, 0) = 0, \qquad e(\Theta_i(\theta,0))=\frac{Dg_i(0)e(\theta)}{|Dg_i(0)e(\theta)|}.
\]
Let \(T(\theta, 0) = (\theta + 1, 0)\) and \(\pi_D(\theta, 0) = 0\). Upon taking the quotient by \(T\), the inner boundary circle \(I = 0\) records the direction at the origin.
Fix \(\xi = e(\theta)\). For \(0 < r \le R\), integrating along the radius and using \eqref{eq:disk-factors} yields
\[
\frac{g_i(r\xi)}{r}=\int_0^1 Dg_i(tr\xi)\xi\,dt=\xi+v,\qquad
Dg_i(r\xi)\xi=\xi+w,\qquad |v|,|w|\le\varepsilon_i.
\]
Since \(dI/dr=2\pi r\), for \(0<I<A\) we have
\begin{equation}\label{eq:disk-radial}
	\partial_I\mathcal{J}_i(\theta,I)
	=\left\langle\frac{g_i(r\xi)}r,Dg_i(r\xi)\xi\right\rangle
	\ge 1-2\varepsilon_i-\varepsilon_i^2>\frac{7}{16}.
\end{equation}
From \eqref{eq:disk-radial} and the invariance of the two endpoints, we know that \(I \mapsto J = \mathcal{J}_i(\theta, I)\) is a strictly increasing bijection on \([0, A]\). Thus
\[
M_i(\theta, I) = (\theta, \mathcal{J}_i(\theta, I)), \qquad M_i^{-1}(\theta, J) = (\theta, \mathcal{I}_i(\theta, J))
\]
are mutually inverse homeomorphisms on the compact annulus \(\mathbb{T} \times [0, A]\). By the inverse function theorem, both are \(C^1\) maps in the interior. On the covering space, by \(\widetilde{g}_i T = T \widetilde{g}_i\) and the uniqueness of the inverse map, we obtain
\[
\mathcal{I}_i(\theta + 1, J) = \mathcal{I}_i(\theta, J), \qquad \Theta_i(\theta + 1, I) = \Theta_i(\theta, I) + 1.
\]
Define the angular displacement in turns by
\[
\Delta_i(\theta,J)=\Theta_i(\theta,\mathcal{I}_i(\theta,J))-\theta,\qquad
\widetilde{g}_i(\theta,\mathcal{I}_i(\theta,J))=(\theta+\Delta_i(\theta,J),J).
\]
\(\mathcal{I}_i\) and \(\Delta_i\) are both continuous and \(1\)-periodic with respect to \(\theta\).

Taking the initial angle \(\theta\) and the endpoint area coordinate \(J\) as variables, define the generating function
\begin{equation}\label{eq:disk-step}
	S_i(\theta,J)=a^{(i)}(x)+J\Delta_i(\theta,J),\qquad
	x=\pi_D\bigl(\theta,\mathcal{I}_i(\theta,J)\bigr).
\end{equation}
In particular, \(S_i(\theta,0)=a^{(i)}(0)\). For \(0<J<A\), the action identity gives
\[
dS_i=\mathcal{I}_i\,d\theta-J\,d(\theta+\Delta_i)+d(J\Delta_i)
=(\mathcal{I}_i-J)\,d\theta+\Delta_i\,dJ.
\]
Integrate with respect to the two variables separately, and then take boundary limits by continuity. For \(J, J' \in [0, A]\) and \(\theta, \theta' \in \mathbb{R}\), we have
\[
S_i(\theta,J')-S_i(\theta,J)=\int_J^{J'}\Delta_i(\theta,u)\,du,
\qquad
S_i(\theta',J)-S_i(\theta,J)=\int_\theta^{\theta'}\bigl(\mathcal{I}_i(s,J)-J\bigr)\,ds.
\]
Therefore \(S_i \in C^1(\mathbb{T} \times [0, A])\), and on the entire closed annulus we have
\begin{equation}\label{eq:disk-step-derivatives}
	\partial_1 S_i(\theta,J)=\mathcal{I}_i(\theta,J)-J,\qquad
	\partial_2 S_i(\theta,J)=\Delta_i(\theta,J).
\end{equation}
Here \(\partial_1 = \partial_\theta\) and \(\partial_2 = \partial_J\), with one-sided derivatives with respect to \(J\) taken at the endpoints. Since \(\mathcal{I}_i(\theta, J) = J\) when \(J = 0, A\), it follows that \(S_i\) is constant on each boundary circle. For any \(\eta_1, \dots, \eta_N \in \mathbb{T}\), we have
\begin{equation}\label{eq:disk-ends}
	\sum_{i=1}^N S_i(\eta_i,0)=a,\qquad
	\sum_{i=1}^N S_i(\eta_i,A)=B .
\end{equation}
The first identity follows by evaluating \eqref{eq:disk-action-sum} at the origin. For the second, fix \(s\in\mathbb{R}\) and set \(\alpha_0=s\), \(\alpha_i=\Theta_i(\alpha_{i-1},A)\) for \(1\le i\le N\). Then \(\alpha_N=f(s)\), and \eqref{eq:disk-action-sum}, \eqref{eq:disk-step}, and \eqref{eq:disk-boundary} give
\[
\sum_{i=1}^N S_i(\alpha_{i-1},A)
=a_g(\iota(s))+A\sum_{i=1}^N(\alpha_i-\alpha_{i-1})
=a_g(\iota(s))+A(f(s)-s)=B.
\]

To allow the intermediate area variables to take arbitrary real values, we first extend \(S_i\) by reflection.  For \(0<u<A/2\), set
\[
\widetilde{S}_i(\theta,-u)=2S_i(\theta,0)-S_i(\theta,u),\qquad
\widetilde{S}_i(\theta,A+u)=2S_i(\theta,A)-S_i(\theta,A-u),
\]
and set \(\widetilde{S}_i=S_i\) on \(0\le J\le A\). Then \(\widetilde{S}_i\in C^1\bigl(\mathbb{T}\times(-A/2,3A/2)\bigr)\). Choose a smooth function \(\chi:\mathbb{R}\to\mathbb{R}\) whose support is compact and contained in \(\bigl(-A/2,3A/2\bigr)\), such that \(\chi\equiv1\) on a neighborhood of \([0,A]\), and define
\[
\widehat{S}_i(\theta,J)=
\begin{cases}
	\chi(J)\widetilde{S}_i(\theta,J), & -A/2<J<3A/2,\\
	0, & \text{otherwise}.
\end{cases}
\]
Then \(\widehat{S}_i\in C^1(\mathbb{T}\times\mathbb{R})\). Moreover, \(\widehat{S}_i=S_i\) on \(\mathbb{T}\times[0,A]\), and \(\widehat{S}_i\) together with its first derivatives is bounded and uniformly continuous. In the sequel we write \(S_i\) for \(\widehat{S}_i\).

\subsection{Generating families and action values}
\label{subsec:disk-composition}

Let \(\ell = N - 1\). Take the coordinates
\[
(\theta, P, \varphi, K) \in \mathbb{T} \times [0, A] \times \mathbb{R}^\ell \times \mathbb{R}^\ell, \qquad \varphi = (\varphi_1, \dots, \varphi_\ell), \quad K = (K_1, \dots, K_\ell).
\]
The real representative of the initial angle \(\theta\) is still denoted by \(\theta\). Treat \(\varphi\) and \(K\) as independent variables,  set \(\varphi_0 = K_N = 0\) by convention, and define
\[
\theta_i = \theta + \varphi_i \quad (0 \le i < N), \qquad J_i = P + K_i \quad (1 \le i \le N), \qquad d_i = \varphi_i - \varphi_{i-1} \quad (1 \le i < N).
\]
At a critical point with respect to the auxiliary variables, the coordinate \(J_i\) coincides with the radial component \(\mathcal{J}_i\) of the corresponding map. By construction,  \(J_N = P\), while \(J_1, \dots, J_{N-1}\) can take arbitrary real values.   Define the generating family
\begin{equation}\label{eq:disk-family}
	S(\theta,P,\varphi,K)
	=\sum_{i=1}^N S_i(\theta+\varphi_{i-1},P+K_i)
	-\sum_{i=1}^{\ell}K_i d_i.
\end{equation}
When the steps are glued together, \(d_i = \Delta_i(\theta_{i-1}, J_i)\) (\(i < N\)). In this case, the correction term in \eqref{eq:disk-family} transforms \(J_i d_i\) in \eqref{eq:disk-step} into \((J_i - K_i)d_i = P d_i\).

The first sum is \(1\)-periodic in \(\theta\), and both it and its first-order partial derivatives are bounded and uniformly continuous. Hence \(S\) is well-defined and is a \(C^1\) function. By \eqref{eq:disk-ends}, we have
\[
S(\theta, 0, \varphi, 0) = a, \qquad S(\theta, A, \varphi, 0) = B \qquad (\varphi \in \mathbb{R}^\ell).
\]

\begin{lemma}\label{lem:disk-recovery}
If \(\partial_\varphi S = \partial_K S = 0\), then \(J_i \in [0, A]\) (\(1 \le i \le N\)). Fix each real representative of \(\theta\), and let \(J_0 = I_0\). Then there exists a unique \((I_0, \theta_N) \in [0, A] \times \mathbb{R}\) satisfying
\[
\widetilde{g}_i(\theta_{i-1}, J_{i-1}) = (\theta_i, J_i) \qquad (1 \le i \le N).
\]
Set \(x_i = \pi_D(\theta_i, J_i)\), \(0 \le i \le N\). Then \(x_i = g_i(x_{i-1})\) (\(1 \le i \le N\)), and
\begin{equation}\label{eq:disk-recovery}
	\partial_\theta S=I_0-P,\qquad
	\partial_P S=\theta_N-\theta,\qquad
	S=a_g(x_0)+P(\theta_N-\theta).
\end{equation}
When \(P = 0\), all \(x_i = 0\), and \(S = a\), while \(\theta_N\) records the terminal direction at the origin. When \(P = A\), \(S = B\) and \(\partial_P S = f(\theta) - \theta\).
\end{lemma}

\begin{proof}
	
Differentiating \eqref{eq:disk-family} with respect to the auxiliary variables gives, for \(1\le i<N\),
\begin{align}
	0&=\partial_{\varphi_i}S
	=\partial_1 S_{i+1}(\theta_i,J_{i+1})-K_i+K_{i+1},
	\label{eq:disk-match-area}\\
	0&=\partial_{K_i}S
	=\partial_2 S_i(\theta_{i-1},J_i)-d_i .
	\label{eq:disk-match-angle}
\end{align}
To eliminate extra solutions that may be introduced by the extension, we start from \(J_N = P \in [0, A]\). In \eqref{eq:disk-match-area}, \(\partial_1 S_{i+1}\) is evaluated at \(J_{i+1}\). Thus, provided \(J_{i+1} \in [0, A]\), it follows from \eqref{eq:disk-step-derivatives} that
\[
J_i = J_{i+1} + K_i - K_{i+1} = J_{i+1} + \partial_1 S_{i+1}(\theta_i, J_{i+1}) = \mathcal{I}_{i+1}(\theta_i, J_{i+1}) \in [0, A].
\]
Proceeding backwards gives \(J_1, \dots, J_N \in [0, A]\). Let
\[
J_0 = I_0 = \mathcal{I}_1(\theta, J_1), \qquad \theta_N := \theta_{N-1} + \Delta_N(\theta_{N-1}, P).
\]
Combining the above recurrence relations, \eqref{eq:disk-step-derivatives} and \eqref{eq:disk-match-angle}, we obtain the matching conditions
\[
J_{i-1} = \mathcal{I}_i(\theta_{i-1}, J_i), \qquad \theta_i - \theta_{i-1} = \Delta_i(\theta_{i-1}, J_i) \qquad (1 \le i \le N).
\]
These are precisely the equations for the stepwise lifts, and they uniquely determine \(I_0\) and \(\theta_N\). In particular,
\[
\widetilde{g}(\theta, I_0) = (\widetilde{g}_N \circ \cdots \circ \widetilde{g}_1)(\theta, I_0) = (\theta_N, P), \qquad x_N = g(x_0).
\]
Fixing \(\varphi, K\) in \eqref{eq:disk-family}, we have
\[
\partial_\theta S=\sum_{i=1}^N\partial_1S_i(\theta_{i-1},J_i)=\sum_{i=1}^N(J_{i-1}-J_i)=I_0-P,
\]
\[
\partial_P S=\sum_{i=1}^N\partial_2S_i(\theta_{i-1},J_i)=\sum_{i=1}^N(\theta_i-\theta_{i-1})=\theta_N-\theta.
\]	
Finally, by \eqref{eq:disk-action-sum}, \eqref{eq:disk-step} and \(K_N=0\),
\[
\begin{aligned}
	S
	&=\sum_{i=1}^N a^{(i)}(x_{i-1})+\sum_{i=1}^N J_i(\theta_i-\theta_{i-1})-\sum_{i=1}^\ell K_i d_i\\
	&=a_g(x_0)+\sum_{i=1}^N(J_i-K_i)(\theta_i-\theta_{i-1})
	=a_g(x_0)+P(\theta_N-\theta).
\end{aligned}
\]	
When \(P \in \{0, A\}\), each step preserves the corresponding boundary circle, so all \(J_i = P\), and hence \(K = 0\). The function values at the two ends are given by \eqref{eq:disk-ends}. When \(P = A\), the chosen lift yields \(\theta_N = f(\theta)\). 
\end{proof}

Fix \(k \in \mathbb{Z}\). At a point satisfying \(0 < P < A\) and \(\partial_\varphi S = \partial_K S = 0\), Lemma \ref{lem:disk-recovery} yields
\[
d(S - kP) = (I_0 - P)\,d\theta + (\theta_N - \theta - k)\,dP.
\]
Hence at an interior critical point, \(I_0 = P\) and \(\theta_N = \theta + k\). Taking \(\widetilde{x}_0 = (\theta, I_0)\) and \(x_0 = \pi_D(\widetilde{x}_0)\), we have
 \begin{equation}\label{eq:disk-critical}
	x_0\in\operatorname{Fix}(g)\cap(\operatorname{int}D\setminus\{0\}),\qquad
	\widetilde{g}(\widetilde{x}_0)=T^k\widetilde{x}_0,\qquad S-kP=a_g(x_0).
\end{equation}
Conversely, let \(x_0\) be a nonzero interior fixed point with winding number \(k\), where the winding number is defined by \eqref{eq:disk-winding}. Starting from a lift \((\theta_0, J_0)\) of \(x_0\), apply \(\widetilde{g}_i\) successively to obtain \((\theta_i, J_i)\). Set
\[
\theta = \theta_0 \bmod \mathbb{Z}, \qquad P = J_N, \qquad \varphi_i = \theta_i - \theta_0, \qquad K_i = J_i - P \quad (1 \le i < N).
\]
For \(1 \le i < N\), \eqref{eq:disk-step-derivatives} gives
\[
\partial_1 S_{i+1}(\theta_i, J_{i+1}) = J_i - J_{i+1} = K_i - K_{i+1}, \qquad \partial_2 S_i(\theta_{i-1}, J_i) = \theta_i - \theta_{i-1} = d_i.
\]
Hence \eqref{eq:disk-match-area}--\eqref{eq:disk-match-angle} hold. Since \(J_N = J_0\) and \(\theta_N - \theta_0 = k\), \eqref{eq:disk-recovery} yields \(d(S - kP) = 0\). Changing the initial lift only shifts all \(\theta_i\) simultaneously by an integer, leaving \((\theta, P, \varphi, K)\) unchanged. The expressions for \(\varphi_i\) and \(K_i\) show that the two constructions are mutually inverse, and by \eqref{eq:disk-critical} the critical value equals \(a_g(x_0)\).

\section{Selection of action values and strict inequalities}
\label{sec:disk-selection}
	
In this section, we fix the generating family \(S\) constructed in Section \ref{sec:disk-family}. By \eqref{eq:disk-critical} and its converse, the interior critical values of \(S - kP\) are precisely the action values of nonzero interior fixed points with winding number \(k \in \mathbb{Z}\). To compare the action values corresponding to different winding numbers, for each \(t \in \mathbb{R}\) we select a constrained critical value \(c(t)\) of \(S - tP\). For related realization results on rational rotation vectors and mean action values on the cotangent bundle of the torus, see Viterbo \cite[Proposition~9.1]{Viterbo2025}.
	
\subsection{The max--min value and its basic estimates}
\label{subsec:disk-maxmin}	
	
Recall that \(\ell=N-1\ge1\) and \(d_i=\varphi_i-\varphi_{i-1}\). Write \(d=(d_1,\dots,d_\ell)\). In \eqref{eq:disk-family}, make the linear change of variables
\[
d=v+w,\qquad K=w-v,\qquad \varphi_i=\sum_{j=1}^i d_j\quad(1\le i\le\ell),\qquad v,w\in\mathbb{R}^\ell.
\]
The inverse is \(v=(d-K)/2\), \(w=(d+K)/2\), and
\[
-\sum_{i=1}^\ell K_i d_i=-(w-v)\cdot(v+w)=|v|^2-|w|^2.
\]
Hence on \(M=\mathbb{T}\times[0,A]\times\mathbb{R}^\ell\times\mathbb{R}^\ell\),
\begin{equation}\label{eq:disk-quadratic}
	\begin{aligned}
		G_t(\theta,P,v,w)&=S(\theta,P,\varphi,K)-tP
		=|v|^2-|w|^2+\mathcal{R}_t(\theta,P,v,w),\\
		\mathcal{R}_t(\theta,P,v,w)
		&=\sum_{i=1}^N S_i(\theta+\varphi_{i-1},P+K_i)-tP .
	\end{aligned}
\end{equation}
For \(1\le i<N\), \(\varphi_i=\sum_{j=1}^i(v_j+w_j)\) and \(K_i=w_i-v_i\). By the chain rule, for \(1\le j\le\ell\),
\[
\partial_{v_j}G_t=\sum_{i=j}^\ell\partial_{\varphi_i}S-\partial_{K_j}S,\qquad
\partial_{w_j}G_t=\sum_{i=j}^\ell\partial_{\varphi_i}S+\partial_{K_j}S.
\]
Subtracting the first equation from the second yields \(2\partial_{K_j}S\), while adding them gives \(2\sum_{i=j}^\ell \partial_{\varphi_i}S\). Taking termwise differences in the latter system of sums shows that \(\nabla_v G_t = \nabla_w G_t = 0\) is equivalent to \(\partial_\varphi S = \partial_K S = 0\). Moreover,
\[
\partial_\theta G_t=\partial_\theta S,\qquad
\partial_P G_t=\partial_P S-t.
\]

We use the Euclidean norm in the lifted coordinates, identify the angle coordinate modulo \(1\), and denote the sup norm by \(\|\cdot\|_\infty\). By Section \ref{subsec:disk-step}, each \(S_i\) and its first-order partial derivatives are bounded and uniformly continuous. Since both arguments of \(S_i\) in \eqref{eq:disk-quadratic} are affine functions of the coordinates, for fixed \(t\), \(\mathcal{R}_t\) and \(d\mathcal{R}_t\) share this property as well. Therefore,
\[
dG_t = (0, 0, 2v, -2w) + d\mathcal{R}_t
\]
is uniformly continuous on the lifted space. When \(w = v\), \(K = 0\).
 Hence, by \eqref{eq:disk-ends},
\begin{equation}\label{eq:disk-diagonal}
	G_t(\theta,0,v,v)=a,\qquad G_t(\theta,A,v,v)=B-tA .
\end{equation}	
	
Let \(\Gamma\) consist of all continuous maps \(\sigma:\mathbb{R}^{\ell}\to M\) for which there exist \(\theta_*\in\mathbb{T}\), \(P_*\in[0,A]\), and \(L>0\) such that
\[
\sigma(z)=(\theta_{*},P_{*},z,0)\qquad(|z|\ge L).
\]
These data may depend on \(\sigma\). Using the same class \(\Gamma\) for all \(t\in\mathbb{R}\), define
\begin{equation}\label{eq:disk-maxmin}
m_t(\sigma)=\min_{z\in\mathbb{R}^\ell}G_t(\sigma(z)),\qquad
c(t)=\sup_{\sigma\in\Gamma}m_t(\sigma).
\end{equation}
When \(|z|\ge L\),
\[
G_t(\sigma(z))=|z|^2+\mathcal{R}_t(\theta_{*},P_{*},z,0)
\ge |z|^2-\|\mathcal{R}_t\|_\infty
\xrightarrow[|z|\to\infty]{}+\infty.
\]
Hence the minimum is attained. If a continuous map \(\mathcal{D} : M \to M\) equals the identity  on some superlevel set \(\{G_t \ge C\}\), then for sufficiently large \(|z|\), \(\mathcal{D}(\sigma(z)) = \sigma(z)\), and therefore \(\mathcal{D} \circ \sigma \in \Gamma\).

\begin{lemma}\label{lem:disk-bounds}
For each \(t\in\mathbb{R}\), \(c(t)\) is finite, and for all \(h>0\),
	\begin{equation}\label{eq:disk-bounds}
		c(t)\ge\max\{a,B-tA\},\qquad
		0\le c(t)-c(t+h)\le hA .
	\end{equation}
\end{lemma}
	
\begin{proof}
Take \(\sigma \in \Gamma\), and denote its \(v,w\) components by \(\sigma_v,\sigma_w\). Since \(\sigma_v(z) = z\) when \(|z| = L\), there exists \(|z_0| < L\) such that \(\sigma_v(z_0) = 0\). Otherwise, \(z \mapsto L\sigma_v(z)/|\sigma_v(z)|\) would map the closed ball continuously onto its boundary while being the identity on the boundary, which contradicts \cite[Corollary~2.15]{Hatcher}. Therefore
\[
m_t(\sigma) \le G_t(\sigma(z_0)) = -|\sigma_w(z_0)|^2 + \mathcal{R}_t(\sigma(z_0)) \le \sup_M |\mathcal{R}_t|.
\]
Take \(\sigma_0 \in \Gamma\), where \(\sigma_0(z) = (\theta_*, P_*, z, 0)\). Then
\[
-\|\mathcal{R}_t\|_\infty \le m_t(\sigma_0) \le c(t) \le \|\mathcal{R}_t\|_\infty.
\]
For \(h > 0\), since \(0 \le P \le A\), we have \(G_t - hA \le G_{t+h} = G_t - hP \le G_t\). Taking the minimum on the image of \(\sigma\) yields
\[
m_t(\sigma) - hA \le m_{t+h}(\sigma) \le m_t(\sigma).
\]	
Taking the supremum over \(\Gamma\) yields \(c(t) - hA \le c(t+h) \le c(t)\).

Fix \(\theta_* \in \mathbb{T}\) and \(P_* \in \{0, A\}\). Set \(C_t := \|\nabla_w \mathcal{R}_t\|_\infty\), and take a continuous function \(\zeta : [0, \infty) \to [0, 1]\) satisfying
\[
\zeta(r) = 1 \quad (0 \le r \le C_t + 1), \qquad \zeta(r) = 0 \quad (r \ge C_t + 2).
\]
Let \(r = |z|\), \(s = \zeta(r)\), and \(\sigma(z) = (\theta_*, P_*, z, s z)\). Then \(\sigma \in \Gamma\), and when \(r \le C_t + 1\), its image lies on the diagonal \(w = v\). Modifying \(w\) alone, we obtain
\[
\mathcal{R}_t(\theta_*, P_*, z, s z) - \mathcal{R}_t(\theta_*, P_*, z, z) = -\int_s^1 \nabla_w \mathcal{R}_t(\theta_*, P_*, z, u z) \cdot z \, du \ge -C_t(1 - s)r.
\]
Hence
\[
G_t(\sigma(z)) - G_t(\theta_*, P_*, z, z) \ge (1 - s^2)r^2 - C_t(1 - s)r = (1 - s)r\big((1 + s)r - C_t\big) \ge 0.
\]
Here \(s = 1\) or \(r > C_t + 1\). Since equality is attained at \(z = 0\), by \eqref{eq:disk-diagonal} we obtain
\[
c(t) \ge m_t(\sigma) = \begin{cases} a, & P_* = 0, \\ B - tA, & P_* = A. \end{cases}\]
\end{proof}	

\subsection{Attainment and localization of constrained critical values}
\label{subsec:disk-localization}

Fix \(t \in \mathbb{R}\), and denote \(c = c(t)\). To find a constrained critical point of \(G_t\) on the level \(c\), we deform \(\sigma \in \Gamma\) satisfying \(m_t(\sigma) > c - \varepsilon\), and let \(\varepsilon \rightarrow 0^+\).

Let \(x = (\theta, P, v, w) \in M\). A vector \(\xi\) is called an admissible direction at \(x\) if \(x + u\xi \in M\) for all sufficiently small \(u > 0\). If \(dG_t(x)[\xi] \le 0\) for every admissible direction \(\xi\), then \(x\) is called a constrained critical point of \(G_t\). Equivalently,
\begin{equation}\label{eq:disk-constrained}
	\partial_\theta G_t=0,\qquad
	\nabla_v G_t=\nabla_w G_t=0,\qquad
	\partial_P G_t
	\begin{cases}
		\le 0 & P=0,\\
		=0 & 0<P<A,\\
		\ge 0 & P=A .
	\end{cases}
\end{equation}
When \(P = 0\), admissible directions satisfy \(\xi_P \ge 0\), and when \(P = A\), they satisfy \(\xi_P \le 0\). By Section~\ref{subsec:disk-maxmin}, every constrained critical point satisfies \(\partial_\varphi S = \partial_K S = 0\), so Lemma~\ref{lem:disk-recovery} applies.

\begin{lemma}\label{lem:disk-localization}
Let \(Y \in \{0, P, A - P\}\), where \(P\) is the area coordinate on \(M\). If there exists \(\delta > 0\) such that for every sufficiently small \(\varepsilon > 0\), there is \(\sigma_\varepsilon \in \Gamma\) satisfying
\begin{equation}\label{eq:disk-localizing}
	G_t(\sigma_\varepsilon(z))\ge c-\varepsilon+\delta Y(\sigma_\varepsilon(z))
	\qquad (z\in\mathbb{R}^\ell).
\end{equation}
then there exists \(x \in M\) satisfying \eqref{eq:disk-constrained}, and
\[
G_t(x) = c, \qquad Y(x) = 0.
\]
In particular, for every \(t \in \mathbb{R}\), \(c(t)\) is a constrained critical value of \(G_t\).	
\end{lemma}

\begin{proof}
To ensure that the deformation remains inside \(M\) throughout, we first adjust the \(P\)-component of the gradient.	Let \(\Pi(u)=\min\{A,\max\{0,u\}\}\) be the projection onto \([0,A]\). For \(x=(\theta,P,v,w)\in M\), define
	\[
	W_P=\Pi(P+\partial_PG_t)-P,\qquad
	W=(\partial_\theta G_t,W_P,\nabla_vG_t,\nabla_wG_t),\qquad
	Z=\frac{W}{1+|W|}.
	\]
Thus \(W(x) = 0\) is equivalent to \eqref{eq:disk-constrained}. Let \(u = P + \partial_P G_t(x)\). Since \(P \in [0, A]\), the projection property gives
\[
0 \ge (u - \Pi(u))(P - \Pi(u)) = -(\partial_P G_t(x) - W_P(x))W_P(x),
\]
and hence \(\partial_P G_t(x)W_P(x) \ge W_P(x)^2\).
Therefore,
\[
dG_t(x)[W(x)] = |W(x)|^2 + (\partial_P G_t(x) - W_P(x))W_P(x) \ge |W(x)|^2,
\]
and hence
\[
dG_t(x)[Z(x)] \ge \frac{|W(x)|^2}{1 + |W(x)|}, \qquad |Z(x)| \le 1.
\]
For \(0 \le s \le 1\), the line segment \(x + sZ(x)\) remains entirely in \(M\), because
\[
P+sZ_P(x)
=P+\frac{sW_P(x)}{1+|W(x)|}
=(1-\tau)P+\tau\Pi(u)\in[0,A],
\qquad
\tau=\frac{s}{1+|W(x)|}\in[0,1].
\]
 Choose a continuous function \(\eta:\mathbb{R}\to[0,1]\) that equals \(1\) on \((-\infty,c+1]\) and \(0\) on \([c+2,\infty)\). For \(0<h\le1\), define
\[
\tau_h(x)=h\eta(G_t(x)),\qquad D_h(x)=x+\tau_h(x)Z(x).
\]
Since \(G_t\) and \(Z\) are continuous and \(1\)-periodic in \(\theta\), the map \(D_h : M \to M\) is well-defined and continuous. It equals the identity on \(\{G_t \ge c + 2\}\). Thus, by the observation following \eqref{eq:disk-maxmin}, \(D_h \circ \sigma \in \Gamma\) for every \(\sigma \in \Gamma\).

In the lifted coordinates, put
\[
\mu(h)=\sup_{|x-y|\le h}\|dG_t(x)-dG_t(y)\|.
\]
By \eqref{eq:disk-quadratic} and the boundedness and uniform continuity of \(d\mathcal{R}_t\),
\[
\mu(h)\le2h+\sup_{|x-y|\le h}\|d\mathcal{R}_t(x)-d\mathcal{R}_t(y)\|\longrightarrow0
\qquad(h\rightarrow0^+).
\]
When \(0 \le s \le \tau_h(x)\), we have \(|sZ(x)| \le h\), and hence
\[
\big|\big(dG_t(x + sZ(x)) - dG_t(x)\big)[Z(x)]\big| \le \mu(h)|Z(x)| \le \mu(h).
\]
	Fixing the direction \(Z(x)\) and integrating along the segment gives
	\begin{equation}\label{eq:disk-deformation}
		\begin{aligned}
			G_t(D_h(x))-G_t(x)
			&=\int_0^{\tau_h(x)}dG_t(x+sZ(x))[Z(x)]\,ds
			\ge \tau_h(x)\bigl(dG_t(x)[Z(x)]-\mu(h)\bigr)\\
			&\ge h\eta(G_t(x))\left(\frac{|W(x)|^2}{1+|W(x)|}-\mu(h)\right).
		\end{aligned}
	\end{equation}
For sufficiently small \(h > 0\), take \(\varepsilon = h^2\) in \eqref{eq:disk-localizing}. Since \(D_h \circ \sigma_{h^2} \in \Gamma\), we may choose \(z_h\) so that \(G_t \circ D_h \circ \sigma_{h^2}\) attains its minimum there. Set \(x_h = \sigma_{h^2}(z_h)\). Then, by \eqref{eq:disk-maxmin},
\[
G_t(D_h(x_h)) = m_t(D_h \circ \sigma_{h^2}) \le c.
\]
Applying \eqref{eq:disk-localizing} and \eqref{eq:disk-deformation} at \(z_h\) and \(x_h\), respectively, and using \(0 \le \eta \le 1\), we obtain
\begin{align*}
	c - h^2 + \delta Y(x_h) &\le G_t(x_h) 
	\le c + h\mu(h) - h\eta(G_t(x_h))\frac{|W(x_h)|^2}{1 + |W(x_h)|} 
	\le c + h\mu(h).
\end{align*}
Since \(Y \ge 0\), it follows that \(G_t(x_h) \to c\), and hence \(\eta(G_t(x_h)) = 1\) for sufficiently small \(h\). Moving the terms to one side and dividing by \(h\) gives
\[
0 \le \frac{\delta}{h}Y(x_h) + \frac{|W(x_h)|^2}{1 + |W(x_h)|} \le h + \mu(h) \to 0.
\]
Therefore \(Y(x_h) \to 0\) and \(W(x_h) \to 0\). Write \(x_h = (\theta_h, P_h, v_h, w_h)\). By \eqref{eq:disk-quadratic} we have
\[
\nabla_{v,w}G_t(x_h) = 2(v_h, -w_h) + \nabla_{v,w}\mathcal{R}_t(x_h),
\]
and thus
\[
2|(v_h, w_h)| = |\nabla_{v,w}G_t(x_h) - \nabla_{v,w}\mathcal{R}_t(x_h)| \le |W(x_h)| + \|\nabla_{v,w}\mathcal{R}_t\|_\infty.
\]
Hence \((v_h, w_h)\) is bounded. By the compactness of \(\mathbb{T} \times [0, A]\), we can extract a subsequence \(h_j \rightarrow 0^+\) and \(x \in M\) such that \(x_{h_j} \to x\). By continuity,
\[
W(x) = 0, \qquad G_t(x) = c, \qquad Y(x) = 0.
\]
When \(Y \equiv 0\), for every \(\varepsilon > 0\), by \eqref{eq:disk-maxmin} we can choose \(\sigma_\varepsilon \in \Gamma\) such that \(m_t(\sigma_\varepsilon) > c - \varepsilon\), so \eqref{eq:disk-localizing} holds. 
\end{proof}

\subsection{Strict inequalities and integer winding numbers}
\label{subsec:disk-strict}

Denote \(D^+(f) = \max_{\theta \in [0,1]}(f(\theta) - \theta)\). In what follows, we use Lemma \ref{lem:disk-localization} to examine the two equality cases in the difference estimate \eqref{eq:disk-bounds}.

\begin{lemma}\label{lem:disk-strict}
If \(D^+(f)<s<t\), then
	\begin{equation}\label{eq:disk-strict}
		c(s)+As<c(t)+At,\qquad
	c(s)>c(t)	 \,\,\, \text{if}\,\,\, c(s)>a.
	\end{equation}
In particular, for every \(t>D^+(f)\), one has \(c(t)>B-At\).
\end{lemma}

\begin{proof}
Let \(\delta = t - s > 0\). By \eqref{eq:disk-bounds},
\[
0 \le c(s) - c(t) \le A\delta.
\]
First suppose \(c(s) - c(t) = A\delta\). For \(\varepsilon > 0\), choose \(\sigma_\varepsilon \in \Gamma\) such that \(m_s(\sigma_\varepsilon) > c(s) - \varepsilon\). For \(x \in \sigma_\varepsilon(\mathbb{R}^\ell)\), we have
\[
G_t(x) = G_s(x) - \delta P \ge m_s(\sigma_\varepsilon) - \delta P > c(s) - \varepsilon - \delta P = c(t) - \varepsilon + \delta(A - P).
\]
Thus \(G_t\) satisfies \eqref{eq:disk-localizing} with \(Y = A - P\). By Lemma \ref{lem:disk-localization}, there exists a constrained critical point of \(G_t\) on the level \(c(t)\) with \(P = A\). At this point, by Lemma \ref{lem:disk-recovery} and \eqref{eq:disk-constrained}, we obtain
\[
0 \le \partial_P G_t = \partial_P S - t = f(\theta) - \theta - t \le D^+(f) - t < 0,
\]
a contradiction. Hence \(c(s) + As < c(t) + At\).

Next suppose \(c(s) = c(t) > a\). For each \(\varepsilon > 0\), choose \(\sigma_\varepsilon \in \Gamma\) such that \(m_t(\sigma_\varepsilon) > c(t) - \varepsilon\). On its image,
\[
G_s(x) = G_t(x) + \delta P \ge m_t(\sigma_\varepsilon) + \delta P > c(s) - \varepsilon + \delta P.
\]
Applying Lemma \ref{lem:disk-localization} to \(G_s\) with \(Y = P\), the resulting constrained critical point \(x\) satisfies \(P = 0\), and by Lemma \ref{lem:disk-recovery},
\[
a < c(s) = G_s(x) = a,
\]
again a contradiction. Thus when \(c(s) > a\), we have \(c(s) > c(t)\).
Finally, for \(t > D^+(f)\), choose \(D^+(f) < s < t\). By \eqref{eq:disk-strict} and \eqref{eq:disk-bounds},
\[
c(t) + At > c(s) + As \ge (B - As) + As = B.\]
	\end{proof}
	
\begin{proposition}\label{prop:disk-selection}
	For each integer \(k>\rho\), write \(c_k=c(k)\). Then
	\begin{equation}\label{eq:disk-selection}
		c_k>b-A(k-\rho),\qquad c_k\ge a,\qquad
		0\le c_k-c_{k+1}<A .
	\end{equation}
If \(c_k>a\), then \(c_k>c_{k+1}\), and there exists \(x_k\in\operatorname{Fix}(g)\cap(\operatorname{int}D\setminus\{0\})\) such that
\[
a_g(x_k)=c_k,\qquad
\widetilde{g}(\widetilde{x}_k)=T^k\widetilde{x}_k
\quad(\widetilde{x}_k\in\pi_D^{-1}(x_k)).
\]
For sufficiently large \(k\), one has \(c_k=a\).
\end{proposition}
	
\begin{proof}
By \eqref{eq:disk-integer}, \(k>\rho\) gives \(k>D^+(f)\). Applying Lemmas~\ref{lem:disk-bounds} and~\ref{lem:disk-strict} to \(k\) and \(k+1\) yields
\[
c_k>B-Ak=b-A(k-\rho),\qquad c_k\ge c_{k+1}\ge a,\qquad c_k+Ak<c_{k+1}+A(k+1).
\]
This proves \eqref{eq:disk-selection}.

If \(c_k > a\), then by \eqref{eq:disk-strict} we have \(c_k > c_{k+1}\). Taking \(t = k\) and \(Y \equiv 0\) in Lemma~\ref{lem:disk-localization} yields a constrained critical point \(x = (\theta, P, v, w)\) satisfying \(G_k(x) = c_k\). By Lemma \ref{lem:disk-recovery},
\[
G_k(x) = a \quad (P = 0), \qquad G_k(x) = B - Ak \quad (P = A).
\]
Since \(c_k > \max\{a, B - Ak\}\), we have \(0 < P < A\). Therefore, by \eqref{eq:disk-constrained} and \eqref{eq:disk-recovery},
\[
I_0 - P = \partial_\theta G_k = 0, \qquad \theta_N - \theta - k = \partial_P G_k = 0, \qquad a_g(\pi_D(\theta, P)) = S - kP = c_k.
\]
By \eqref{eq:disk-critical}, \(x_k := \pi_D(\theta, P)\) is the desired nonzero interior fixed point. Since \(\widetilde{g}T = T\widetilde{g}\), the winding number condition holds for any lift of \(x_k\).

Finally, fixing \(\theta, \varphi, K\) and differentiating \eqref{eq:disk-family} with respect to \(P\), we obtain
\[
|\partial_P S| = \left|\sum_{i=1}^N \partial_2 S_i(\theta + \varphi_{i-1}, P + K_i)\right| \le \sum_{i=1}^N \|\partial_2 S_i\|_\infty =: C_* < \infty.
\]
Since the decomposition, lifts, and extensions are fixed, \(C_*\) is independent of \(k\). If \(c_k > a\), then the above interior critical point satisfies \(k = \partial_P S\), and hence \(|k| \le C_*\). Together with \(c_k \ge a\), this gives
\[
c_k = a \qquad \text{for all } \,k > \max\{\rho, C_*\}. 
\]
\end{proof}

When \(c_k = a\), the origin already realizes this action value. This equality alone cannot determine whether a nonzero fixed point with winding number \(k\) exists.

\section{Minimal periods and winding numbers}
\label{sec:disk-periods}

Let \(G:D\to D\) be a \(C^1\) diffeomorphism of the closed disk preserving the area form \(\omega\), and let \(A=\int_D\omega\). Fix an action function \(a_G\) and set \(b_0=a_\partial(G)\). For each integer \(n\ge1\), write
\[
E_1(G)=a_G(\operatorname{Fix}(G)),\qquad S_n(G)=\{\bar{a}_G(z):\operatorname{per}_G(z)=n\},
\]
\[
I_1(G)=\operatorname{conv}\bigl(E_1(G)\cup\{b_0\}\bigr)=
\left[\min\bigl(E_1(G)\cup\{b_0\}\bigr),\,\max\bigl(E_1(G)\cup\{b_0\}\bigr)\right].
\]
By the Brouwer fixed point theorem \cite[Theorem~1.9, p.~31]{Hatcher}, \(E_1(G)\) is nonempty. By the continuity of \(a_G\) and the compactness of \(\operatorname{Fix}(G)\), \(E_1(G)\) is also compact. Denote by \(S_n^{\mathrm{int}}(G)\) the set of mean action values realized by interior orbits in \(S_n(G)\). In what follows, we count only distinct mean action values, writing \(+\infty\) when there are infinitely many.

Let \(\phi\) denote Euler's totient function and \(\nu(n)\) the number of distinct prime divisors of \(n\). For integers \(H\ge0\), set
\[
Z_n=\{k\in\mathbb{Z}:\gcd(k,n)=1\},
\]
\[
C_n(H)=\min_{m\in\mathbb{Z}}\#\bigl((m,m+H]\cap Z_n\bigr),\qquad
h(n)=\min\{H\in\mathbb{Z}_{\ge1}:C_n(H)\ge1\}.
\]
Since \(Z_n+n=Z_n\), the minimum in the definition of \(C_n(H)\) is attained. It suffices to take \(0 \le m < n\). Every \(n\) consecutive integers form a complete residue system modulo \(n\), so \(C_n(n) = \phi(n) \ge 1\).
Thus every block of \(H\) consecutive integers contains at least \(C_n(H)\) integers coprime to \(n\), and \(h\) is Jacobsthal's function \cite[Section 1.5]{Granville2022}. If \(i<j\) are consecutive elements of \(Z_n\), then \(j-i\le h(n)\), since \((i,i+h(n)]\) meets \(Z_n\). In particular, 
\[
Z_1=\mathbb{Z},\qquad C_1(H)=H,\qquad h(1)=\phi(1)=1,\qquad \nu(1)=0.
\]

\begin{proposition}\label{prop:disk-periods}
For every integer \(n\ge1\) and every nonempty open interval \(J\subseteq I_1(G)\),
\begin{equation}\label{eq:disk-existence}
	{J\cap S_n(G)\ne\varnothing
		\qquad\left(|J|\ge\frac{Ah(n)}{n}\right).}
\end{equation}
Without any restriction on \(|J|\),
\begin{equation}\label{eq:disk-count}
	\#\bigl(J\cap S_n(G)\bigr)
	\ge\#\bigl(J\cap S_n^{\mathrm{int}}(G)\bigr)
	\ge \frac{|J|}{A}\phi(n)-2^{\nu(n)+1}.
\end{equation}
	If $b_0\notin J$, then
	\begin{equation}\label{eq:disk-block}
		\#\bigl(J\cap S_n(G)\bigr)
		=\#\bigl(J\cap S_n^{\mathrm{int}}(G)\bigr)
		\ge C_n\!\left(\left\lfloor\frac{n|J|}{A}\right\rfloor\right).
	\end{equation}
\end{proposition}

\begin{proof}
 For every \(z\in\operatorname{Fix}(G^n)\), we have \(a_{G,n}(z)=n\bar{a}_G(z)\). We select action values in \(nJ\) and use winding numbers coprime to \(n\) to determine the minimal period. Write
\[
nJ=\{nx:x\in J\}=(u,v),\qquad
H=\left\lfloor\frac{v-u}{A}\right\rfloor=\left\lfloor\frac{n|J|}{A}\right\rfloor.
\]
Fix a boundary lift \(f_0\) of \(G\). For \(g=G^n\), take
\[
f=f_0^n,\quad \beta = \rho(f) = n\rho(f_0), \quad b = a_\partial(g) = nb_0,  \quad a_g=a_{G,n}=\sum_{j=0}^{n-1}a_G\circ G^j.
\]
These relations are obtained in Section \ref{subsec:disk-area}. For \(p \in \operatorname{Fix}(G) \cap \operatorname{int} D\), choose \(L_p\) as in Section \ref{subsec:disk-isotopy}, and denote
\[
L_p(0) = p, \qquad G_p = L_p^{-1} \circ G \circ L_p, \qquad G_p(0) = 0, \qquad G_p^n = L_p^{-1} \circ G^n \circ L_p.
\]
By \eqref{eq:disk-conjugacy}, choose \(a_{G_p}\). Since \(L_p\) is the identity map near \(\partial D\),  \(G_p\) and \(G\) can share the same boundary lift \(f_0\), and their boundary actions are the same. Hence both \(b\) and \(\beta\) are independent of \(p\). For \(z \in \operatorname{Fix}(G^n)\), the correction terms in \eqref{eq:disk-conjugacy} cancel, and by the conjugation relations we obtain
\[
\operatorname{per}_{G_p}(L_p^{-1} z) = \operatorname{per}_G(z), \qquad a_{G_p, n}(L_p^{-1} z) = a_{G, n}(z).
\]
Let \(\widetilde{G}_p\) be the lift of \(G_p\) determined by \(f_0\). By uniqueness, \(\widetilde{G}_p^n\) is the lift of \(G_p^n\). For \(z \in \operatorname{Fix}(G^n) \setminus \{p\}\), its minimal period \(e = \operatorname{per}_G(z)\) divides \(n\), so we may write \(n = me\). Take any lift \(\widetilde{z}_p\) of \(L_p^{-1} z\), and define the integers \(k_p(z), w_p(z)\) as in \eqref{eq:disk-winding}, namely
\[
\widetilde{G}_p^n(\widetilde{z}_p) = T^{k_p(z)}\widetilde{z}_p, \qquad \widetilde{G}_p^e(\widetilde{z}_p) = T^{w_p(z)}\widetilde{z}_p.
\]
Both integers are independent of the choice of the lift of the point. By the same proof as in Lemma \ref{lem:disk-coprime}, from \(\widetilde{G}_p T = T\widetilde{G}_p\) we obtain
\[
T^{k_p(z)}\widetilde{z}_p = \widetilde{G}_p^n(\widetilde{z}_p) = (\widetilde{G}_p^e)^m(\widetilde{z}_p) = T^{mw_p(z)}\widetilde{z}_p.
\]
Therefore,
\begin{equation}\label{eq:disk-primitive}
	{\RevColor{}k_p(z)=m w_p(z)=\frac ne\,w_p(z),\qquad \frac ne\mid\gcd(k_p(z),n).}
\end{equation}
If \(k_p(z) \in Z_n\), then \(m = 1\), so \(\operatorname{per}_G(z) = e = n\). This conclusion also holds for boundary points.

\textbf{Action values of forward and inverse iterations.}  We apply Proposition~\ref{prop:disk-selection} to the forward and inverse iterates, allowing different centers. For each iterate and its chosen center, we use one generating family for all winding numbers.  If \(p \in \operatorname{Fix}(G)\) satisfies \(a_G(p) < b_0\), then by Lemma \ref{lem:boundary}, \(p\) is an interior point. For \(G_p^n\), the action value at the center is \(a_{G_p, n}(0) = n a_G(p)\). By \eqref{eq:disk-selection} and the last conclusion of the proposition, for an integer \(k > \beta\) we have
\begin{equation}\label{eq:disk-forward}
	\begin{gathered}
		c_k>b-A(k-\beta),\qquad 0\le c_k-c_{k+1}<A,\\
		c_k\ge n a_G(p),\qquad c_k=n a_G(p)\quad(k\gg1).
	\end{gathered}
\end{equation}
When \(c_k > n a_G(p)\), we have \(c_k > c_{k+1}\). Transforming the point \(x_k\) given by Proposition \ref{prop:disk-selection} for \(G_p^n\) back to the original coordinates yields
\[
z_k := L_p(x_k) \in \operatorname{Fix}(G^n) \cap (\operatorname{int} D \setminus \{p\}), \qquad a_{G,n}(z_k) = c_k, \qquad k_p(z_k) = k.
\]
If furthermore \(k \in Z_n\), then by \eqref{eq:disk-primitive} we have \(\operatorname{per}_G(z_k) = n\), and hence \(\bar{a}_G(z_k) = c_k/n \in S_n^{\mathrm{int}}(G)\).

For the inverse map, using the normalization of Section \ref{subsec:disk-area} and taking the boundary lift \(f_0^{-1}\), we obtain
\[
a_{G^{-1}} = -a_G \circ G^{-1}, \qquad a_\partial(G^{-1}) = -b_0, \qquad \rho(f_0^{-n}) = -\beta.
\]
For \(z \in \operatorname{Fix}(G^n)\), we have
\[
a_{G^{-1}, n}(z) = -\sum_{j=1}^n a_G(G^{-j}z) = -\sum_{j=0}^{n-1} a_G(G^j z) = -a_{G,n}(z).
\]
Since \(G\) and \(G^{-1}\) have the same periodic orbits and the same minimal periods, it follows that
\[
S_n(G^{-1}) = -S_n(G), \qquad S_n^{\mathrm{int}}(G^{-1}) = -S_n^{\mathrm{int}}(G), \qquad I_1(G^{-1}) = -I_1(G).
\]
To construct the second sequence of action values, let \(p' \in \operatorname{Fix}(G)\) satisfy \(a_G(p') > b_0\). By Lemma \ref{lem:boundary}, \(p'\) is an interior point. Taking \(p'\) as the center, we have \(a_{G^{-1}}(p') = -a_G(p') < -b_0\). The lift of \(G_{p'}^{-1}\) determined by the boundary lift \(f_0^{-1}\) is \((\widetilde{G}_{p'})^{-1}\). For \(z \in \operatorname{Fix}(G^n) \setminus \{p'\}\), applying \(\widetilde{G}_{p'}^{-n}\) to both sides of the defining equation for \(k_{p'}(z)\) gives
\[
\widetilde{z}_{p'} = T^{k_{p'}(z)}\widetilde{G}_{p'}^{-n}(\widetilde{z}_{p'}), \qquad \widetilde{G}_{p'}^{-n}(\widetilde{z}_{p'}) = T^{-k_{p'}(z)}\tilde{z}_{p'}.
\]

Denote by \(c_j^-\) the action values selected for \(G_{p'}^{-n}\) by Proposition \ref{prop:disk-selection}, where \(j > -\beta\). For an integer \(k < \beta\), set \(d_k = -c_{-k}^-\). Applying \eqref{eq:disk-forward} to \(G^{-1}\) with boundary data \((-\beta, -b)\) and taking \(j = -k\), we obtain
\[
c_{-k}^- > -b - A(\beta - k), \qquad d_{k-1} = -c_{-(k-1)}^- = -c_{-k+1}^-.
\]
Hence
\begin{equation}\label{eq:disk-backward}
	\begin{gathered}
		d_k=-c^-_{-k}<b+A(\beta-k),\qquad
		0\le d_{k-1}-d_k=c_{-k}^--c_{-k+1}^-<A,\\
		d_k\le n a_G(p'),\qquad
		d_k=n a_G(p')\quad(k\ll0).
	\end{gathered}
\end{equation}
When \(d_k < n a_G(p')\), we have \(c_{-k}^- > -n a_G(p')\) and \(d_{k-1} > d_k\).  For \(G_{p'}^{-n}\), denote the corresponding fixed point with winding number \(-k\) by \(x_{-k}^-\). Returning to the original coordinates, the interior point \(z_k^- := L_{p'}(x_{-k}^-) \ne p'\) lies in \(\operatorname{Fix}(G^n)\) and satisfies
\[
a_{G,n}(z_k^-) = -a_{G^{-1},n}(z_k^-) = -c_{-k}^- = d_k, \qquad k_{p'}(z_k^-) = k.
\]
If furthermore \(k \in Z_n\), then by \eqref{eq:disk-primitive} we have \(\operatorname{per}_G(z_k^-) = n\), and hence \(\bar{a}_G(z_k^-) = d_k/n \in S_n^{\mathrm{int}}(G)\).

\textbf{Interval on one side of \(b_0\).} Assume \(b_0 \notin J\). By Lemma \ref{lem:boundary}, \(J \cap S_n(G) = J \cap S_n^{\mathrm{int}}(G)\). If necessary, replace \((G, J)\) by \((G^{-1}, -J)\), so that we may assume \(v \le b\). Since \(\min I_1(G) \le u/n < b_0\), the left endpoint of \(I_1(G)\) belongs to \(E_1(G)\). Choose \(p \in \operatorname{Fix}(G)\) such that
\[
n a_G(p) = n \min I_1(G) \le u < v \le b.
\]
When \(H = 0\), the lower bound in \eqref{eq:disk-block} holds trivially. Let \(H \ge 1\). By \eqref{eq:disk-forward}, for sufficiently large \(k\) we have \(c_k = n a_G(p) < v\), so we may take
\[
r = \min\{k \in \mathbb{Z} : k > \beta, \, c_k < v\}.
\]
By the minimality of \(r\) and \eqref{eq:disk-forward}, we have
\[
\begin{aligned}
	c_r &> c_{r-1} - A \ge v - A && (r - 1 > \beta), \\
	c_r &> b - A(r - \beta) \ge b - A \ge v - A && (r - 1 \le \beta).
\end{aligned}
\]
Therefore, for an integer \(0 \le j < H\), by \eqref{eq:disk-forward} we obtain
\begin{equation}\label{eq:disk-inside}
	v>c_{r+j}=c_r-\sum_{i=r}^{r+j-1}(c_i-c_{i+1})
	>v-(j+1)A\ge v-HA\ge u.
\end{equation}
When \(j = 0\), the sum in \eqref{eq:disk-inside} is empty. Even if \(v - u = HA\), these \(H\) action values all lie in \((u, v)\) and are strictly greater than \(n a_G(p)\). By Proposition \ref{prop:disk-selection},
\[
c_{r+j} > c_{r+j+1} \qquad (0 \le j < H - 1).
\]
Hence, by \eqref{eq:disk-primitive}, the distinct \(k \in [r, r + H) \cap Z_n\) give distinct mean action values \(c_k/n\), all realized by interior orbits of minimal period \(n\). Therefore
\[
\begin{aligned}
	\#(J \cap S_n(G)) = \#(J \cap S_n^{\mathrm{int}}(G)) \ge \#([r, r + H) \cap Z_n) 
	= \#((r - 1, r + H - 1] \cap Z_n) \ge C_n(H).
\end{aligned}
\]
This proves \eqref{eq:disk-block}. When \(|J| \ge Ah(n)/n\), we have \(H \ge h(n)\), and hence \(C_n(H) \ge 1\), so  \eqref{eq:disk-existence} holds.

\textbf{Connecting the two  sequences of action values across \(b_0\).} Assume \(b_0 \in J\), so that \(u < b < v\). Even if \(v - u \ge Ah(n)\), the lengths  \(b - u\) and \(v - b\) may both be smaller than \(Ah(n)\). For this reason, we connect the two sequences  of action values on \(Z_n\).

Since \(b_0\) lies in the interior of \(I_1(G)\), both endpoints belong to \(E_1(G)\). Choose fixed points \(p, p'\) realizing the left and right endpoints, respectively. By Lemma \ref{lem:boundary}, both are interior points, and
\[
n a_G(p) \le u < b < v \le n a_G(p').
\]

Using \(p\) and \(p'\) as centers, respectively, we construct two sequences  of action values according to \eqref{eq:disk-forward} and \eqref{eq:disk-backward}. The winding numbers for \(k > \beta\) are defined relative to \(p\), while those for \(k < \beta\) are defined relative to \(p'\). Both sequences share the boundary data \((\beta, b)\), and no assumption \(k_p(z) = k_{p'}(z)\) is needed. For \(k \in Z_n\), set
\[
s_k =
\begin{cases}
	d_k, & k < \beta, \\
	b, & k = \beta, \\
	c_k, & k > \beta.
\end{cases}
\]
The middle row is used only when \(\beta \in Z_n\). Fix \(k \in Z_n\) satisfying \(u < s_k < v\). We first show that \(s_k/n \in J \cap S_n(G)\). If \(k \ne \beta\), then
\[
\begin{aligned}
	d_k = s_k < v \le n a_G(p') \quad (k < \beta), \qquad 
	c_k = s_k > u \ge n a_G(p) \quad (k > \beta).
\end{aligned}
\]
Hence the corresponding orbit obtained from \eqref{eq:disk-forward} or \eqref{eq:disk-backward} is an interior orbit with mean action \(s_k/n\) and, by \eqref{eq:disk-primitive}, minimal period \(n\).

If \(k=\beta \in Z_n\), then \(\rho(f_0^n) = \beta \in \mathbb{Z}\). By the boundary fixed-point criterion in \eqref{eq:disk-integer}, there exists \(\theta \in \mathbb{R}\) such that \(f_0^n(\theta) = \theta + \beta\). Take \(z = \iota(\theta)\). Since \(L_p^{-1}z = z\), we have
\[
G^n(z) = z, \qquad \widetilde{G}_p^n(\theta, A) = (f_0^n(\theta), A) = T^\beta(\theta, A).
\]
Hence \(k_p(z) = \beta\), and \(\gcd(\beta, n) = 1\). By \eqref{eq:disk-primitive} and Lemma~\ref{lem:boundary}, we obtain
\[
\operatorname{per}_G(z) = n, \qquad \bar{a}_G(z) = b_0 = s_\beta/n.
\]
This proves the above assertion.

To control the decrease between adjacent terms, we next show that \(s_k + Ak\) is strictly increasing on \(Z_n\). By \eqref{eq:disk-boundary}, write \(B = b + A\beta\). From \eqref{eq:disk-forward} and \eqref{eq:disk-backward}, for all integers \(k\) in the corresponding range we have
\[
\begin{aligned}
	(d_k + Ak) - (d_{k-1} + A(k - 1)) &= A - (d_{k-1} - d_k) > 0 && (k < \beta), \\
	(c_{k+1} + A(k + 1)) - (c_k + Ak) &= A - (c_k - c_{k+1}) > 0 && (k > \beta).
\end{aligned}
\]
Thus, after restricting to \(Z_n\) on both sides of \(\beta\), strict monotonicity is preserved. At the junction, the boundary estimates from the two  sequences give
\[
d_k + Ak < B \quad (k < \beta), \qquad s_\beta + A\beta = B \quad (\beta \in Z_n), \qquad c_k + Ak > B \quad (k > \beta).
\]
For \(i, j \in Z_n\) satisfying \(i < j\) and \(i \le \beta \le j\), we therefore have
\[
A(j - i) - (s_i - s_j) = [B - (s_i + Ai)] + [(s_j + Aj) - B] > 0.
\]
Both bracketed quantities are nonnegative. The first vanishes only when \(i = \beta\), and the second vanishes only when \(j = \beta\). Since \(i < j\), they cannot both vanish. Hence, for adjacent \(i < j\) in \(Z_n\), we obtain
\begin{equation}\label{eq:disk-cross}
	s_i-s_j<A(j-i)\le Ah(n).
\end{equation}
Indeed, \((i, i + h(n)]\) meets \(Z_n\) by definition, so \(j - i \le h(n)\). This estimate requires no assumption that \(s_k\) is monotone at the junction.

Now assume \(v - u \ge Ah(n)\). By \eqref{eq:disk-forward} and \eqref{eq:disk-backward}, we have
\[
s_k = n a_G(p') \ge v \quad (k \ll 0), \qquad s_k = n a_G(p) \le u \quad (k \gg 1).
\]
Since \(1 + n\mathbb{Z} \subseteq Z_n\), the set \(Z_n\) is unbounded both above and below. Thus the index set \(\{k \in Z_n : s_k \le u\}\) is nonempty and bounded below. Take
\[
j = \min\{k \in Z_n : s_k \le u\}, \qquad i = \max\{k \in Z_n : k < j\}.
\]
By the minimality of \(j\), we have \(s_i > u\). Since \(i\) and \(j\) are adjacent in \(Z_n\), \eqref{eq:disk-cross} yields
\[
u < s_i < s_j + A(j - i) \le u + Ah(n) \le v.
\]
By the realization procedure above, \(s_i/n \in J \cap S_n(G)\). This proves \eqref{eq:disk-existence}, including the case \(v - u = Ah(n)\).

\textbf{Counting distinct mean action values.}
To prove \eqref{eq:disk-count}, we adopt the inclusion-exclusion method in \cite[Section~2.1, proof of Lemma~5]{LWY2023}. Fix real numbers \(\alpha < \gamma\).
  Let \(\operatorname{rad}(n)\) denote the product of the distinct prime factors of \(n\), with the convention \(\operatorname{rad}(1) = 1\). For each positive divisor \(d\) of \(\operatorname{rad}(n)\),
\[
\#((n\alpha, n\gamma) \cap d\mathbb{Z}) = \left\lceil \frac{n\gamma}{d} \right\rceil - \left\lfloor \frac{n\alpha}{d} \right\rfloor - 1 = \frac{n(\gamma - \alpha)}{d} + \varepsilon_d, \qquad |\varepsilon_d| \le 1.
\]
Using \(\sum_{d \mid \operatorname{rad}(n)} (-1)^{\nu(d)} n/d = \phi(n)\) and the inclusion-exclusion principle, we obtain
\begin{equation}\label{eq:disk-coprime-count}
	\bigl|\#\bigl((n\alpha,n\gamma)\cap Z_n\bigr)-(\gamma-\alpha)\phi(n)\bigr|
	{\RevColor{}{}=\left|\sum_{d\mid\operatorname{rad}(n)}(-1)^{\nu(d)}\varepsilon_d\right|}
	\le 2^{\nu(n)}.
\end{equation}
The sum contains \(2^{\nu(n)}\) terms, and when \(n = 1\) it has only the single term \(d = 1\).

If \(b_0 \notin J\), set \(X = n|J|/A\) and \(H = \lfloor X \rfloor\). For any \(m \in \mathbb{Z}\),
\[
(m, m + X) \cap \mathbb{Z} \subseteq (m, m + H] \cap \mathbb{Z}.
\]
Taking \(\alpha = m/n\) and \(\gamma = (m + X)/n\) in \eqref{eq:disk-coprime-count}, we obtain
\[
\#((m, m + H] \cap Z_n) \ge \#((m, m + X) \cap Z_n) \ge \frac{X}{n}\phi(n) - 2^{\nu(n)}.
\]
Minimizing over \(m\) and using \eqref{eq:disk-block}, we have
\begin{equation}\label{eq:disk-count-side}
	\#\bigl(J\cap S_n(G)\bigr)
	{\RevColor{}{}=\#\bigl(J\cap S_n^{\mathrm{int}}(G)\bigr)}
	\ge C_n(H)
	\ge\frac{|J|}{A}\phi(n)-2^{\nu(n)}.
\end{equation}

If \(b_0 \in J\), the estimate \eqref{eq:disk-cross} cannot guarantee that the action values selected from the two sequences are distinct. To avoid double counting, set
\[
J_- = J \cap (-\infty, b_0), \qquad J_+ = J \cap (b_0, \infty).
\]
Since \(J_-\) and \(J_+\) are mutually disjoint and \(|J_-| + |J_+| = |J|\), applying \eqref{eq:disk-count-side} to these two intervals separately gives
\[
\begin{aligned}
	\#(J \cap S_n^{\mathrm{int}}(G)) &\ge \#((J \setminus \{b_0\}) \cap S_n(G)) 
	= \#(J_- \cap S_n(G)) + \#(J_+ \cap S_n(G)) \\
	&\ge \frac{|J_-| + |J_+|}{A}\phi(n) - 2 \cdot 2^{\nu(n)} = \frac{|J|}{A}\phi(n) - 2^{\nu(n)+1}.
\end{aligned}
\]
The first inequality follows from Lemma \ref{lem:boundary}, since the mean action value of every boundary periodic orbit is \(b_0\). This proves \eqref{eq:disk-count}.

\end{proof}

\section{Mean action spectra and minimal periods}
\label{sec:disk-spectrum}

Let \(F : D \to D\) be a \(C^1\) diffeomorphism preserving the area form \(\omega\), and choose the action function \(a_F\) according to the convention of Section~\ref{subsec:disk-area}. We continue using the notation of Section~\ref{sec:introduction}. With \(G = F^q\) and \(n = 1\),  Proposition~\ref{prop:disk-periods}, gives orbits whose minimal periods under \(F\) divide \(q\). To prescribe the minimal period \(q\), take \(G = F^{m_q}\) and \(n = \operatorname{rad}(q)\).

\subsection{Mean actions and periods under iteration}
\label{subsec:disk-iteration}	
	
By the Brouwer fixed point theorem \cite[Theorem~1.9]{Hatcher} and the compactness of \(\operatorname{Fix}(F^q)\), the set
\[
E_q(F) = \frac{1}{q} a_{F,q}(\operatorname{Fix}(F^q)) = \bigcup_{e \mid q} S_e(F)
\]
is nonempty and compact. If \(d \mid q\), then \(E_d \subseteq E_q\) and \(I_d \subseteq I_q\). When applying Proposition \ref{prop:disk-periods} to an interval of positive length, it suffices to take its interior, as the interval length remains unchanged. If the interval degenerates to a single point, the counting lower bound holds trivially.

Take \(d \in \mathbb{N}\) and set \(G = F^d\), \(a_G = a_{F,d}\). If \(j \ge 1\) and \(G^j(x) = x\), then by Section \ref{subsec:disk-area} we have
\[
a_{G,j} = a_{F,dj}, \qquad \bar{a}_G(x) = \frac{a_{F,dj}(x)}{j} = d\bar{a}_F(x), \qquad E_j(G) = dE_{dj}(F).
\]
In particular, combining the iteration formula for the boundary mean action, we obtain
\begin{equation}\label{eq:disk-iterate-actions}
	a_\partial(G)=d a_\partial(F),\qquad
	E_1(G)=d E_d(F),\qquad I_1(G)=d I_d(F).
\end{equation}
\(G\) and \(F\) have the same set of periodic points. If \(e = \operatorname{per}_F(x)\), then \(G^j(x) = x\) if and only if \(e \mid dj\), or equivalently, \(\frac{e}{\gcd(e,d)} \mid j\). Hence
\begin{equation}\label{eq:disk-iterate-periods}
	\operatorname{per}_G(x)=\frac{e}{\gcd(e,d)},\qquad
	d\operatorname{per}_G(x)=\operatorname{lcm}(e,d).
\end{equation}

In what follows, we illustrate optimality using radial twist maps. In the coordinates of Section~\ref{subsec:disk-area}, take \(K \in C^\infty([0, A])\), set \(F_K(0) = 0\), and write
\begin{equation}\label{eq:disk-twist}
	F_K(\theta,I)=(\theta+K'(I),I)\quad (0<I\le A), \qquad a_{F_K}(I)=K(I)-IK'(I).
\end{equation}
This is the action formula in \cite[Lemma~2.9]{ABHS}, where we adopt the notation and normalization of the present paper. Rescale the disk to the unit disk, set \(t = I/A\) and \(R^2 = A/\pi\), and take the radial function in that lemma to be
\[
h_K(t) = \frac{K(A) - K(At)}{R^2}, \qquad h_K(1) = 0, \qquad -2h_K'(t) = 2\pi K'(I).
\]
Changing the sign of the action and restoring the area scale, we obtain
\[
-R^2(h_K(t) - t h_K'(t)) + K(A) = K(I) - IK'(I).
\]
The map \(F_K(z) = e^{2\pi i K'(\pi|z|^2)} z\) is smooth at the origin, preserves area, and has inverse \(F_{-K}\). The action function is constant on each concentric circle and is therefore equal to the mean action of any periodic orbit on that circle. In particular, \(a_\partial(F_K) = K(A) - AK'(A)\). The origin is a fixed point. For \(I > 0\), \(F_K^q(z) = z\) if and only if \(q K'(I) \in \mathbb{Z}\). In this case, the minimal period is the denominator of \(K'(I)\) in lowest terms, namely
\begin{equation}\label{eq:disk-twist-period}
	{j=qK'(I)\in\mathbb Z,\qquad}\operatorname{per}_{F_K}(z)=\frac q{\gcd(j,q)}.
\end{equation}

\subsection{Gaps and the closure of the mean action spectrum}
\label{subsec:disk-gap}

\begin{proof}[Proof of Theorem~\ref{thm:disk-gap}]
	
	Write \(\operatorname{int} J = (a, b)\) and let \(G = F^q\). By \eqref{eq:disk-iterate-actions}, we have
	\[
	(qa, qb) \subseteq I_1(G), \qquad q(b - a) = q|J| \ge A, \qquad S_1(G) = qE_q(F).
	\]
Taking \(n = 1\) and \(h(1) = 1\) in \eqref{eq:disk-existence} yields \(\operatorname{int} J \cap E_q \ne \varnothing\), which gives \eqref{eq:disk-gap-existence}.

Every bounded connected component of the complement of \(E_q\) or \(P_q\) is contained in \(I_q\) and is disjoint from \(E_q\), so its length is strictly less than \(A/q\).For either set, choose a gap of length \(\ell > 0\) if one exists. Since the gaps are disjoint, at most \(|I_q|/\ell\) have length at least \(\ell\). Thus a largest gap exists. If there is no gap, the supremum in the definition is \(0\). This proves \eqref{eq:disk-gaps}.

Take \(u, v \in \Sigma(F)\) with \(u < v\). Choose orbits realizing \(u, v\) with minimal periods \(d_1, d_2\), respectively. For every \(q\) divisible by \(\operatorname{lcm}(d_1, d_2)\), we have \(u, v \in E_q\). Every \(t \in [u, v] \setminus E_q\) lies in a gap of \(E_q\) whose two endpoints belong to \(E_q\). Taking the endpoint closer to \(t\) yields
\[
\sup_{t \in [u,v]} \operatorname{dist}(t, E_q) \le \frac{1}{2}\operatorname{gap}(E_q) < \frac{A}{2q}.
\]
Letting \(q \to \infty\) along these common multiples gives
\[
[u, v] \subseteq \overline{\Sigma(F)}.
\]
Approximating any two points of \(\overline{\Sigma(F)}\) by points of \(\Sigma(F)\) now shows that \(\overline{\Sigma(F)}\) is an interval. It is compact since \(\Sigma(F) \subseteq [\min_D a_F, \max_D a_F]\).

For each \(q\), take \(y_q \in E_q\) closest to \(a_\partial(F)\). If the two differ, the open interval between them lies in \(I_q\) and is disjoint from \(E_q\). By \eqref{eq:disk-gap-existence} we obtain
\[
\operatorname{dist}(a_\partial(F), E_q) = |a_\partial(F) - y_q| < \frac{A}{q}.
\]
Letting \(q \to \infty\) yields \(a_\partial(F) \in \overline{\Sigma(F)}\).

To demonstrate optimality, fix \(q \ge 1\). For \(s \in \mathbb{N}\), take in \eqref{eq:disk-twist}
\[
K_s(I) = \frac{I^{s+1}}{(s+1)qA^s}, \qquad qK_s'(I) = (I/A)^s, \qquad a_{F_{K_s}}(I) = -\frac{sI^{s+1}}{(s+1)qA^s}.
\]
For \(0 < I < A\), we have \(0 < qK_s'(I) < 1\) and \(qK_s'(A) = 1\). By \eqref{eq:disk-twist-period}, the fixed points of \(F_{K_s}^q\) are precisely the origin and all boundary points. Hence
\[
E_q = P_q = \left\{-\frac{sA}{(s+1)q}, \, 0\right\}, \qquad \operatorname{gap}(E_q) = \operatorname{gap}(P_q) = \frac{s}{s+1}\frac{A}{q} \xrightarrow{s \to \infty} \frac{A}{q}. \]
	\end{proof}

\subsection{Orbits of prescribed minimal period}
\label{subsec:disk-exact}

\begin{proof}[Proof of Theorem~\ref{thm:disk-exact}]
	
Fix \(q \ge 2\). Let \(d = m_q\), \(n = \operatorname{rad}(q)\), and \(G = F^d\), so that \(dn = q\). Denote by \(v_p(e)\) the exponent of the prime \(p\) in the factorization of \(e\). For a periodic point \(x\), let \(e = \operatorname{per}_F(x)\). By \eqref{eq:disk-iterate-periods}, \(\operatorname{per}_G(x) = n\) if and only if \(\operatorname{lcm}(e, d) = q\). In this case \(e \mid q\), and for every prime factor \(p \mid q\),
\[
v_p(d) = v_p(q) - 1, \qquad v_p(q) = \max\{v_p(e), v_p(d)\} > v_p(d).
\]
Hence for each \(p \mid q\) we have \(v_p(e) = v_p(q)\), and thus \(e = q\). Conversely, \(\operatorname{lcm}(q, d) = q\). Combining the equalities at the periodic points with \(\bar{a}_G = d\bar{a}_F\), we obtain
\begin{equation}\label{eq:disk-reduction}
	\begin{gathered}
		{\RevColor{}\{x:\operatorname{per}_G(x)=n\}=\{x:\operatorname{per}_F(x)=q\},}\\
		S_n(G)=dS_q(F),\qquad S_n^{\mathrm{int}}(G)=dS_q^{\mathrm{int}}(F).
	\end{gathered}
\end{equation}
In fact, among all divisors \(d'\) of \(q\), the largest one that forces \(e = q\) via \(\operatorname{lcm}(e, d') = q\) is \(m_q\). When \(d' \mid m_q\), the above argument still holds. Otherwise, there exists \(p \mid q\) such that \(v_p(d') = v_p(q)\), and then \(\operatorname{lcm}(q/p, d') = q\).

Since \(n\) and \(q\) have the same prime factors, we have \(Z_n = Z_q\). By the definition in Section \ref{sec:disk-periods} and the Euler product formula \cite[(27.3.3)]{ApostolDLMF}, we obtain
\[
C_n(H) = C_q(H), \qquad h(n) = h(q), \qquad \nu(n) = \nu(q), \qquad d\phi(n) = \phi(q).
\]
For \(J \subseteq I_{m_q}(F)\), by \eqref{eq:disk-iterate-actions} we have \(dJ \subseteq dI_{m_q}(F) = I_1(G)\), and \(a_\partial(G) = d a_\partial(F)\). By \eqref{eq:disk-reduction}, multiplication by \(d\) gives a bijection from \(J \cap S_q(F)\) to \(dJ \cap S_n(G)\), and the same holds for interior orbits. Moreover,
\[
\frac{Ah(n)}{n} = d\delta_q, \qquad \frac{|dJ|}{A}\phi(n) = \frac{|J|}{A}\phi(q), \qquad \frac{n|dJ|}{A} = \frac{q|J|}{A}.
\]
If \(|J| > 0\), then \(dJ\) and \(\operatorname{int}(dJ)\) have the same length. Applying  \eqref{eq:disk-existence}, \eqref{eq:disk-count}, and \eqref{eq:disk-block} to \(G\) and \(\operatorname{int}(dJ)\) yields \eqref{eq:disk-exact-hit}, \eqref{eq:disk-exact-count}, and \eqref{eq:disk-exact-block}, respectively. If \(a_\partial(F) \notin J\), then by Lemma \ref{lem:boundary} we have \(J \cap S_q = J \cap S_q^{\mathrm{int}}\).	
	
\textbf{Attainment of the minimum.} Fix \(L > 0\), and let \(H = \lfloor qL/A \rfloor\). Since \(Z_q + q = Z_q\), we may choose \(M \in \{0, \dots, q - 1\}\) attaining the minimum in the definition of \(C_q(H)\). Also, since \(qL/A < H + 1\), we can choose a sufficiently large \(s \in \mathbb{N}\) such that
\[
(H + 1)\frac{s}{s + 1} > \frac{qL}{A}.
\]
Take in \eqref{eq:disk-twist}
\begin{equation}\label{eq:disk-min-twist}
	K(I)=\frac Mq I+\frac{H+1}{(s+1)qA^s}I^{s+1},\qquad
	qK'(I)=M+(H+1)(I/A)^s.
\end{equation}
The linear terms in \(K - IK'\) cancel, so
\[
a_{F_K}(I) = -\frac{A}{q}(H + 1)\frac{s}{s + 1}\left(\frac{I}{A}\right)^{s+1}, \qquad a_\partial(F_K) = a_{F_K}(A) < -L < 0 = a_{F_K}(0).
\]
Hence \(J = (-L, 0) \subseteq I_1(F_K) \subseteq I_{m_q}(F_K)\), and \(a_\partial(F_K) \notin J\). By \eqref{eq:disk-min-twist}, \(qK'\) maps \([0, A]\) bijectively onto \([M, M + H + 1]\). By \eqref{eq:disk-twist-period}, the positive-radius circles whose points are fixed by \(F_K^q\) correspond to \(qK'(I) = M + j\), \(1 \le j \le H + 1\). The corresponding area coordinates and mean action values are respectively
\[
I^{(j)} = A\left(\frac{j}{H + 1}\right)^{1/s}, \qquad v_j = -\frac{Aj}{q}\frac{s}{s + 1}\left(\frac{j}{H + 1}\right)^{1/s}.
\]
The sequence \(v_j\) decreases strictly with \(j\). The last term is \(v_{H+1} = a_\partial(F_K) < -L\). For \(1 \le j \le H\), we have
\[
0 < -v_j < \frac{Aj}{q} \le \frac{AH}{q} \le L.
\]
Therefore, precisely \(v_1, \dots, v_H\) lie in \(J\), and this remains true even when \(qL/A\) is an integer. If \(H = 0\), the outer boundary is the only positive-radius circle fixed pointwise by \(F_K^q\), and its action value does not lie in \(J\). By \eqref{eq:disk-twist-period},
\[
\#(J \cap S_q(F_K)) = \#(J \cap S_q^{\mathrm{int}}(F_K)) = \#\{1 \le j \le H : \gcd(M + j, q) = 1\} = C_q(H).
\]
Combining with \eqref{eq:disk-exact-block} yields \eqref{eq:disk-minimum}.

\textbf{Optimality of the threshold and coefficients.} If \(0 < L < \delta_q\), then \(H < h(q)\), so \(C_q(H) = 0\). The example realizing \eqref{eq:disk-minimum} therefore rules out every smaller positive threshold in \eqref{eq:disk-exact-hit}, even for \(J \subseteq I_1(F)\).

Fix \(q\), and take \(L = rA\) with \(r \in \mathbb{N}\). Among every \(rq\) consecutive integers, exactly \(r\phi(q)\) are coprime to \(q\), so
\[
\#(J \cap S_q^{\mathrm{int}}(F_K)) = C_q(rq) = r\phi(q).
\]
If the coefficient in \eqref{eq:disk-exact-count} is increased to \(c > 1\) while allowing an error of any constant \(B_q\) depending only on \(q\), then necessarily
\[
r\phi(q) \ge cr\phi(q) - B_q, \qquad (c - 1)r\phi(q) \le B_q \qquad (r \in \mathbb{N}).
\]
Letting \(r \to \infty\) yields a contradiction. 

	\end{proof}

\begin{proof}[Proof of Remark~\ref{rem:disk-prime-powers}]
	
	When \(q = p^r\), \(m_q = q/p\), \(Z_q = \mathbb{Z} \setminus p\mathbb{Z}\), and \(h(q) = 2\). By Theorem~\ref{thm:disk-exact}, the optimal threshold on \(I_{q/p}\) is \(2A/q\).

Assume \(J \subseteq I_q\) and \(J \cap S_q = \varnothing\), with \(|J| \ge 4A/q\). Let \(\operatorname{int} J = (u, v)\). By \eqref{eq:disk-gap-existence}, we may take
\[
u' \in E_q \cap (u, u + A/q), \qquad v' \in E_q \cap (v - A/q, v).
\]
Since \(J \cap S_q = \varnothing\), the minimal periods of the orbits realizing \(u', v'\) in \(E_q\) are proper divisors of \(q = p^r\). Every proper divisor divides \(q/p = m_q\), so \(u', v' \in E_{m_q}\). Therefore,
\[
(u', v') \subseteq I_{m_q}, \qquad v' - u' > |J| - \frac{2A}{q} \ge \frac{2A}{q} = \delta_q,
\]
which contradicts \eqref{eq:disk-exact-hit}. The above argument only provides a sufficient condition on \(I_q\). \end{proof}

\subsection{Approximation on a fixed interval}
\label{subsec:disk-approx}

\begin{proof}[Proof of Corollary~\ref{cor:disk-approx}]
	
Let \(q \ge 2\), and set \(r = \nu(q)\). By the minimality of \(h(q)\), there exist \(h(q) - 1\) consecutive integers each of which is divisible by some prime factor of \(q\). Hence \(h(q) - 1 \le C(r)\),  where \(C(r)\) is the maximum length of such a sequence of consecutive integers as the set of \(r\) distinct primes varies over all such sets. Using Iwaniec's estimate for \(C(r)\) \cite[Corollary, p.~226]{Iwaniec1978} when \(r \ge 2\), and \(h(p^a) = 2\) when \(r = 1\), we obtain
\[
h(q) \ll r^2 \log^2(2r) \ll \log^2(2q).
\]
Here \(X \ll Y\) means that there exists an absolute constant \(C > 0\) such that \(X \le CY\). In fact, since \(q \ge (r + 1)!\),  we have \(\log q \ge (r/2)\log(1 + r/2)\), and hence \(r\log(2r) \ll \log(2q)\). In particular, \(\delta_q \to 0\).

Following the notation in the corollary, write \(m = \operatorname{lcm}(d_1, d_2)\). If \(m\operatorname{rad}(m) \mid q\), then for every prime \(p \mid m\) we have \(v_p(m_q) = v_p(q) - 1 \ge v_p(m)\). Since \(d_1, d_2 \mid m\), we have
\[
m \mid m_q, \qquad \{u, v\} \subseteq E_m(F), \qquad [u, v] \subseteq I_m(F) \subseteq I_{m_q}(F).
\]
Take \(q\) sufficiently large so that \(\delta_q \le v - u\). For \(t \in [u, v]\), set \(y = \min\{t, v - \delta_q\}\). Then
\[
t \in [y, y + \delta_q] \subseteq [u, v], \qquad (y, y + \delta_q) \cap S_q \ne \varnothing,
\]
where the latter follows from \eqref{eq:disk-exact-hit}. Hence \(\operatorname{dist}(t, S_q) < \delta_q\) for every \(t\), which gives \eqref{eq:disk-approx-intro}.

By the Euler product formula \cite[(27.3.3)]{ApostolDLMF},
\begin{equation}\label{eq:disk-relative}
	\frac{2^{\nu(q)}\sqrt q}{\phi(q)}
	=\prod_{p\mid q}\frac{2p^{1-v_p(q)/2}}{p-1}
	\le\prod_{p\in\{2,3,5\}}\frac{2\sqrt p}{p-1}=\sqrt{30}.
\end{equation}
Indeed, each factor is at most \(2\sqrt{p}/(p - 1)\), and for \(p \ge 7\) this upper bound is at most \(1\). For any nonempty open interval \(J \subseteq (u, v)\), dividing \eqref{eq:disk-exact-count} by \(\phi(q)\) yields
\[
\frac{\#(J \cap S_q)}{\phi(q)} \ge \frac{|J|}{A} - \frac{2^{\nu(q)+1}}{\phi(q)} \ge \frac{|J|}{A} - 2\sqrt{\frac{30}{q}}.
\]
Taking the limit inferior along multiples of \(m\operatorname{rad}(m)\) yields \eqref{eq:disk-approx-count-intro}. If both endpoints are realized by fixed points, one may take \(m = 1\).
	\end{proof}

\subsection{Density of minimal periods and cumulative counts}
\label{subsec:disk-density}

\begin{proof}[Proof of Corollary~\ref{cor:disk-density-count}]

Fix \(m \in \mathbb{N}\) and a nonempty open interval \(J \subseteq I_m(F)\) of length \(L\). Using the counting convention of \eqref{eq:disk-TN-intro}, allowing counts to be \(+\infty\), let \(G = F^m\), \(a_G = a_{F,m}\). For \(e, n \in \mathbb{N}\), denote
\[
B_e = S_e^{\mathrm{int}}(F) \cap J, \qquad D_m(n) = \{e \in \mathbb{N} : e/\gcd(e, m) = n\}.
\]
The sets \(D_m(n)\) corresponding to distinct \(n\) are pairwise disjoint. If \(e \in D_m(n)\), then \(e = n\gcd(e, m)\), so \(n \mid e \mid mn\). By \eqref{eq:disk-iterate-actions} and \eqref{eq:disk-iterate-periods}, \(mJ \subseteq mI_m(F) = I_1(G)\), and
\begin{equation}\label{eq:disk-period-union}
	S_n^{\mathrm{int}}(G)\cap mJ
	=m\left(\bigcup_{e\in D_m(n)} B_e\right).
\end{equation}
Indeed, an interior periodic point \(x\) of minimal period \(e\) under \(F\) has minimal period \(n\) under \(G\) if and only if \(e \in D_m(n)\), in which case \(\bar{a}_G(x) = m\bar{a}_F(x)\). The sets \(B_e\) may overlap. Since multiplication by \(m\) does not change cardinality, \eqref{eq:disk-period-union} and \eqref{eq:disk-count} yield
\begin{equation}\label{eq:disk-common-estimate}
	\begin{aligned}
		\sum_{e\in D_m(n)}\#B_e
		\ge \#\left(\bigcup_{e\in D_m(n)}B_e\right)
		=\#\bigl(S_n^{\mathrm{int}}(G)\cap mJ\bigr)
		\ge \frac{mL}{A}\phi(n)-2^{\nu(n)+1}.
	\end{aligned}
\end{equation}

\textbf{\textup{(i)} Lower density.} By \eqref{eq:disk-relative}, \(2^{\nu(n)+1}/\phi(n) \le 2\sqrt{30/n}\). Choose \(n_0 \ge 2\) such that \(2\sqrt{30/n_0} < mL/A\). When \(n \ge n_0\), the right-hand side of \eqref{eq:disk-common-estimate} is strictly positive, so we may take
\[
e_n \in T_J(F) \cap D_m(n), \qquad n \le e_n \le mn.
\]
When \(n_0 \le n \le \lfloor Q/m \rfloor\), we have \(e_n \le Q\). Since the sets \(D_m(n)\) are pairwise disjoint, the chosen \(e_n\) are pairwise distinct. Thus, when \(Q \ge mn_0\),
\[
\#(T_J(F) \cap [1, Q]) \ge \lfloor Q/m \rfloor - n_0 + 1 \ge \frac{Q}{m} - n_0.
\]
Dividing both sides by \(Q\) and taking the limit inferior yields \eqref{eq:disk-density-intro}. If \(m = 1\), then \(D_1(n) = \{n\}\), so \(e_n = n\) for \(n \ge n_0\).

\textbf{\textup{(ii)} Cumulative counting.} Let \(X = \lfloor Q/m \rfloor\), and assume \(Q \ge 2m\). If \(2 \le n \le X\) and \(e \in D_m(n)\), then \(2 \le n \le e \le mn \le Q\). Since the sets \(D_m(n)\) are pairwise disjoint, each period \(e\) appears at most once. By  \eqref{eq:disk-TN-intro} and \eqref{eq:disk-common-estimate},
\begin{equation}\label{eq:disk-sum}
	\begin{aligned}
		N_J(F;Q)
		{\RevColor{}{}=\sum_{e=2}^{Q}\#B_e}
		\ge\sum_{n=2}^X\sum_{e\in D_m(n)}\#B_e\ge\frac{mL}{A}\sum_{n=2}^X\phi(n)-2\sum_{n=2}^X2^{\nu(n)}.
	\end{aligned}
\end{equation}
Recall that \(\tau(n)\) is the number of positive divisors of \(n\), among which exactly \(2^{\nu(n)}\) are squarefree. By the summatory formulas \cite[(27.11.6) and (27.11.2)]{ApostolDLMF}, we obtain
\begin{equation}\label{eq:disk-arithmetic-sums}
	\sum_{n\le X}\phi(n)=\frac3{\pi^2}X^2+O(X\log X),\qquad
	\sum_{n\le X}2^{\nu(n)}\le\sum_{n\le X}\tau(n)=O(X\log X).
\end{equation}
In \eqref{eq:disk-sum}, the sum of \(\phi(n)\) omits only the single term \(\phi(1) = 1\). Since
\[
0 \le \frac{Q^2}{m^2} - X^2 = \left(\frac{Q}{m} - X\right)\left(\frac{Q}{m} + X\right) < \frac{2Q}{m}, \qquad X\log X \le \frac{Q}{m}\log Q,
\]
substituting \eqref{eq:disk-arithmetic-sums} into \eqref{eq:disk-sum} yields
\[
N_J(F; Q) \ge \frac{3mL}{\pi^2 A}X^2 - O_{A, L, m}(X\log X) \ge \frac{3L}{\pi^2 Am}Q^2 - O_{A, L, m}(Q\log Q).
\]
This proves \eqref{eq:disk-cumulative-intro}. The implied constant is independent of \(F\) and of the position of \(J\).

\textbf{Optimality of the lower density.} Fix \(A, L > 0\) and \(m \ge 1\). Extend Hutchings's half-turn construction \cite[Remark~1.3]{Hutchings2016} to a cyclic permutation of \(m\) disks. For the corresponding constructions for a cyclic permutation of sectors and four disks, see \cite[discussion following (71)]{ABHS} and \cite[Example~4.3]{Qu2025}, respectively.

Let \(\mathcal{R} = R_{1/m}\) denote rotation about the origin by \(1/m\) turns. Take an open disk \(U\) centered at \(c \ne 0\) such that \(\overline{U} \subseteq \operatorname{int} D \setminus \{0\}\) and \(\mathcal{R}^j \overline{U}\) (\(0 \le j < m\)) are pairwise disjoint. In the area coordinates \((\theta, s)\) centered at \(c\), set \(s = \pi|z - c|^2\) and \(A_U = \int_U \omega\). Take \(K \in C^\infty([0, A_U])\) such that
\[
K(s) = mL \text{ near } 0, \qquad K(s) = 0 \text{ near } A_U.
\]
Let
\[
H(\theta, s) = (\theta + K'(s), s) \quad (0 < s < A_U), \qquad H(c) = c, \qquad H|_{D \setminus U} = \mathrm{id}, \qquad F = \mathcal{R} \circ H.
\]
Since \(H\) is a near-identity map near \(c\) and \(\partial U\), it extends smoothly. Therefore, \(F\) is a smooth area-preserving diffeomorphism.
 Writing \(c = (c_1, c_2)\) and \(z = (x, y)\), we have
\[
s\,d\theta = \frac{1}{2}\big((x - c_1)\,dy - (y - c_2)\,dx\big), \qquad \lambda - s\,d\theta = du, \qquad u(z) = \frac{1}{2}(c_1 y - c_2 x).
\]
Thus \(s\,d\theta\) extends smoothly to \(c\). Since \(F^*\lambda = H^*\mathcal{R}^*\lambda = H^*\lambda\), by \eqref{eq:disk-twist} and the primitive transformation formula of Section \ref{subsec:disk-area}, we may take
\[
a_F(z) =
\begin{cases}
	K(s) - sK'(s) + u(z) - u(H(z)), & z \in U, \\
	0, & z \in D \setminus U.
\end{cases}
\]	
	
Near \(\partial U\), \(H\) is the identity map and \(K = K' = 0\), so the two formulas agree. Also, \(F(0) = 0\) and \(F^j(c) = \mathcal{R}^j c\), whence
\[
\operatorname{per}_F(c) = m, \qquad a_{F,m}(c) = a_F(c) = K(0) = mL, \qquad \bar{a}_F(0) = 0.
\]
Here, when summing along the orbit of \(c\), only the term at \(c\) is nonzero. In particular, \(\bar{a}_F(c) = L\), so \(J = (0, L) \subseteq I_m(F)\).

Any periodic orbit with nonzero mean action must pass through \(U\). Take \(z \in U\) on such an orbit, and let \(e = \operatorname{per}_F(z)\). Since \(H(U) = U\) and \(H\) fixes every point of the other disks,
\[
F^j(U) = \mathcal{R}^j U \quad (j \ge 0), \qquad z = F^e(z) \in U \cap \mathcal{R}^e U.
\]
Because the disks are pairwise disjoint, we must have \(m \mid e\). Hence \(T_J(F) \subseteq m\mathbb{N}\). Combining this with \eqref{eq:disk-density-intro}, when \(Q \ge mn_0\) we obtain
\[
\lfloor Q/m \rfloor - n_0 + 1 \le \#(T_J(F) \cap [1, Q]) \le \lfloor Q/m \rfloor.
\]
Therefore, the natural density of \(T_J(F)\) is \(1/m\).

\textbf{Optimality of the cumulative count for \(m = 1\).} The lower bound in \eqref{eq:disk-optimal-count-intro} is given by  \eqref{eq:disk-cumulative-intro}. To prove the reverse inequality, fix \(s \in \mathbb{N}\) and set
\[
T_s = \frac{(s + 1)L}{sA}, \qquad K_s(I) = \frac{T_s I^{s+1}}{(s + 1)A^s}, \qquad F_s = F_{K_s}.
\]
By \eqref{eq:disk-twist}, \(K_s'(I) = T_s(I/A)^s\), \(a_{F_s}(I) = -L(I/A)^{s+1}\). In particular, \(\bar{a}_{F_s}(0) = 0\) and \(a_\partial(F_s) = -L\), so \(J = (-L, 0) \subseteq I_1(F_s)\). When \(0 < I < A\), the lifted rotation angle increases strictly from \(0\) to \(T_s\), while the action decreases strictly. For each \(e \ge 2\), each reduced fraction \(k/e \in (0, T_s)\) determines a unique circle of minimal period \(e\). For any point \(z\) on this circle,
\[
I = \pi|z|^2 = A\left(\frac{k}{eT_s}\right)^{1/s}, \qquad \bar{a}_{F_s}(z) = -L\left(\frac{k}{eT_s}\right)^{1+1/s}.
\]
Conversely, by \eqref{eq:disk-twist-period}, every value in \(S_e^{\mathrm{int}}(F_s) \cap J\) arises in this way, and distinct \(k\) yield distinct values. Hence, by \eqref{eq:disk-coprime-count},
\[
\#(S_e^{\mathrm{int}}(F_s) \cap J) = \#((0, eT_s) \cap Z_e) = T_s\phi(e) + O(2^{\nu(e)}).
\]
Fixing \(F_s\), summing over \(2 \le e \le Q\), and using \eqref{eq:disk-arithmetic-sums}, we obtain
\[
N_J(F_s; Q) = \frac{3T_s}{\pi^2}Q^2 + O_{A, L, s}(Q\log Q), \qquad \lim_{Q \to \infty} \frac{N_J(F_s; Q)}{Q^2} = \frac{3T_s}{\pi^2}.
\]
Therefore, for each fixed \(s\), the lower bound in \eqref{eq:disk-optimal-count-intro} does not exceed \(3T_s/\pi^2\). First taking the limit in \(Q\) and then letting \(s \to \infty\), we obtain the upper bound \(3L/(\pi^2 A)\).

If both endpoints are required to be realized by fixed points, take \(\widehat{F}_s = R_{-T_s} \circ F_s\). Since \(R_{-T_s}^*\lambda = \lambda\), we may choose \(a_{\widehat{F}_s} = a_{F_s}\).  Its center and all boundary points are fixed points, with action values \(0\) and \(-L\), respectively. When \(0 < I < A\), the lifted rotation angle runs through \((-T_s, 0)\). Since reflection \(k \mapsto -k\) preserves \(Z_e\), we have
\[
\#((-eT_s, 0) \cap Z_e) = \#((0, eT_s) \cap Z_e), \qquad N_J(\widehat{F}_s; Q) = N_J(F_s; Q),
\]
so the same upper bound is obtained under this restriction. 

	\end{proof}

In these twist map examples, each circle counted by \(N_J\) contains infinitely many geometrically distinct periodic orbits, but \eqref{eq:disk-TN-intro} counts only one ordered pair for each circle.

\section{Period sequences and asymptotic sharpness for a fixed map}
\label{sec:limits}	

\subsection{Approximating the closure of the mean action spectrum}
\label{subsec:disk-universal}
	
We continue using the notation of Sections \ref{sec:introduction} and \ref{sec:disk-spectrum}. Denote by \(d_{\mathrm{H}}\) the Hausdorff distance between nonempty compact subsets of \(\mathbb{R}\) \cite[Section~2.4]{Hutchinson1981}. If \(C \subseteq \mathbb{R}\) is compact and \(\varnothing \ne B \subseteq C\), then
\[
d_{\mathrm{H}}(\overline{B}, C) = \sup_{t \in C} \operatorname{dist}(t, \overline{B}) = \sup_{t \in C} \operatorname{dist}(t, B).
\]
In particular, by Section \ref{subsec:disk-iteration}, \(E_q\) is nonempty and compact, so
\[
\overline{S_q} \subseteq E_q = \bigcup_{e \mid q} S_e \subseteq \overline{\Sigma(F)}.
\]

\begin{proposition}\label{prop:universal}	
	Fix \(A>0\). Let \((q_j)_{j\ge1}\) be a sequence of positive integers tending to infinity. The following conditions are equivalent.
	
	\begin{enumerate}[label=\textup{(\roman*)}]
		\item For every \(m\in\mathbb{N}\), there exists \(j_m\in\mathbb{N}\) such that \begin{equation}\label{eq:disk-divisibility}
			m\mid q_j\qquad (j\ge j_m).
		\end{equation}
		\item For every area-preserving \(C^1\) diffeomorphism \(F\) of the closed disk of area \(A\),
	\begin{equation}\label{eq:disk-hausdorff-E}
		\lim_{j\to\infty} d_{\mathrm H}\bigl(E_{q_j}(F),\overline{\Sigma(F)}\bigr)=0.
	\end{equation}
		\item For every map \(F\) as above for which \(\overline{\Sigma(F)}\) is nondegenerate, the set \(S_{q_j}(F)\) is nonempty for all sufficiently large \(j\), and
		\begin{equation}\label{eq:disk-hausdorff-S}
			\lim_{j\to\infty} d_{\mathrm H}\bigl(\overline{S_{q_j}(F)},\overline{\Sigma(F)}\bigr)=0.
		\end{equation}
	\end{enumerate}
\end{proposition}	
\begin{proof}
\textup{(i)} \(\Rightarrow\) \textup{(iii)}. Fix an \(F\) for which \(\overline{\Sigma(F)}\) is nondegenerate. By Theorem~\ref{thm:disk-gap}, we may write \(\overline{\Sigma(F)}=[a_-,a_+]\), where \(a_-<a_+\). Fix \(0<\varepsilon<(a_+-a_-)/2\). By the definition of the closure, we may take two periodic orbits whose mean actions \(u,v\) satisfy
\[
a_-\le u<a_-+\varepsilon<a_+-\varepsilon<v\le a_+.
\]
Let the minimal periods of these two orbits be \(d_1, d_2\), respectively, and set \(m = \operatorname{lcm}(d_1, d_2)\). Applying \eqref{eq:disk-divisibility} to \(m\operatorname{rad}(m)\), just as in Section \ref{subsec:disk-approx}, for sufficiently large \(j\) we have
\[
m\operatorname{rad}(m) \mid q_j, \qquad m \mid m_{q_j}, \qquad [u, v] \subseteq I_m(F) \subseteq I_{m_{q_j}}(F).
\]
Since \(\delta_{q_j} \to 0\), we may also assume \(\delta_{q_j} \le v - u\). By \eqref{eq:disk-exact-hit}, \((u, v) \cap S_{q_j} \ne \varnothing\). Furthermore, by \eqref{eq:disk-approx-intro} in Corollary \ref{cor:disk-approx},
\[
\sup_{t \in [u, v]} \operatorname{dist}(t, S_{q_j}) \le \delta_{q_j} = \frac{Ah(q_j)}{q_j}.
\]
For \(t \in [a_-, a_+]\), take \(s = \min\{v, \max\{u, t\}\} \in [u, v]\). Then
\[
\begin{aligned}
	\operatorname{dist}(t, S_{q_j}) \le |t - s| + \operatorname{dist}(s, S_{q_j}) 
	\le \max\{u - a_-, a_+ - v\} + \delta_{q_j} < \varepsilon + \delta_{q_j}.
\end{aligned}
\]
Taking the supremum over \(t\) yields
\[
d_{\mathrm{H}}(\overline{S_{q_j}}, \overline{\Sigma(F)}) \le \varepsilon + \delta_{q_j}.
\]
First taking the limit superior as \(j \to \infty\) and then letting \(\varepsilon \rightarrow 0^+\), we obtain \eqref{eq:disk-hausdorff-S}.

\textup{(iii)} \(\Rightarrow\) \textup{(ii)}. If \(\overline{\Sigma(F)}\) is nondegenerate, then for sufficiently large \(j\), the inclusion relation \(\overline{S_{q_j}} \subseteq E_{q_j} \subseteq \overline{\Sigma(F)}\) and \eqref{eq:disk-hausdorff-S} yield
\[
d_{\mathrm{H}}\bigl(E_{q_j}, \overline{\Sigma(F)}\bigr) \le d_{\mathrm{H}}\bigl(\overline{S_{q_j}}, \overline{\Sigma(F)}\bigr) \to 0.
\]
If \(\overline{\Sigma(F)}\) consists of a single point, then \(E_q = \overline{\Sigma(F)}\) for every \(q\). Hence \eqref{eq:disk-hausdorff-E} holds in both cases.

\textup{(ii)} \(\Rightarrow\) \textup{(i)}. If condition \textup{(i)} fails, then  there exist \(m \ge 2\) and a subsequence \((q_{j_k})\) such that \(m \nmid q_{j_k}\) for every \(k\). Fix \(L > 0\), and take the smooth map \(F\) constructed in Section \ref{subsec:disk-density} in the proof of the optimality of the lower density in Corollary \ref{cor:disk-density-count}\textup{(i)}. Let \(U\) be the disk centered at \(c\) in this construction, and let \(\mathcal{R} = R_{1/m}\). Adopting the normalization used there, we have
\[
a_F|_{D \setminus U} = 0, \qquad F(0) = 0, \qquad \bar{a}_F(0) = 0, \qquad \bar{a}_F(c) = L.
\]
The disks \(\mathcal{R}^i U\) (\(0 \le i < m\)) are pairwise disjoint. Therefore, for \(q = q_{j_k}\),
\[
U \cap F^q(U) = U \cap \mathcal{R}^q U = \varnothing.
\]
If \(F^q(x) = x\), then every point \(F^i(x)\) on the orbit is also fixed by \(F^q\), so none of them lies in \(U\). Thus
\[
\bar{a}_F(x) = \frac{1}{q}\sum_{i=0}^{q-1} a_F(F^i(x)) = 0.
\]
Since \(0, L \in \Sigma(F)\) and the origin is a fixed point, we obtain
\[
E_{q_{j_k}}(F) = \bigcup_{e \mid q_{j_k}} S_e(F) = \{0\}, \qquad d_{\mathrm{H}}\bigl(E_{q_{j_k}}(F), \overline{\Sigma(F)}\bigr) \ge \operatorname{dist}(L, \{0\}) = L.
\]
This contradicts \eqref{eq:disk-hausdorff-E}.
\end{proof}	
	
The nondegeneracy assumption in \textup{(iii)} cannot be removed. For example, for \(F = \mathrm{id}_D\), take \(a_F = 0\); then \(\overline{\Sigma(F)} = \{0\}\), and \(S_q = \varnothing\) whenever \(q \ge 2\).
The sequences \(q_j = j!\) and \(q_j = \operatorname{lcm}(1, \dots, j)\) both satisfy \eqref{eq:disk-divisibility}. Neither the sequence of primes nor the sequence of powers of a fixed prime satisfies this condition. The following example shows that for a single map, even if \eqref{eq:disk-divisibility} fails, the two Hausdorff distances may still tend to zero simultaneously.

\subsection{Two gap estimates for a single analytic twist}
\label{subsec:disk-analytic-twist}

The twist map used in Section~\ref{subsec:disk-gap} to show the optimality of the gap estimate \eqref{eq:disk-gaps} depends on \(q\). We now fix the map and let \(q\to\infty\).

\begin{proposition}\label{prop:twist} On the standard disk of area \(A\), take the real-analytic twist map \(F = F_K\) from \eqref{eq:disk-twist}, where \(F(0) = 0\), and
\begin{equation}\label{eq:disk-fixed-twist}
	K(I)=\frac{I^2}{2A},\qquad F(\theta,I)=(\theta+I/A,I), \quad(0<I\le A).
\end{equation}
For every \(q\ge1\),
\begin{equation}\label{eq:disk-fixed-gap}
	\operatorname{gap}(E_q)=\operatorname{gap}(P_q)
	=\frac Aq\left(1-\frac1{2q}\right).
\end{equation}
For every \(q\ge2\), \(S_q\) is a nonempty finite set. Put
\[
\Gamma_q=\frac{\operatorname{gap}(S_q)}{\delta_q}
=\frac{q\operatorname{gap}(S_q)}{Ah(q)},\qquad
m_q=\frac{q}{\operatorname{rad}(q)}.
\]
If \(m_q\ge2\), then
\begin{equation}\label{eq:disk-normalized-gap}
	1-\frac1{m_q}\le\Gamma_q<1.
\end{equation}
Equality holds on the left-hand side if and only if \(q = p^s\), where \(p\) is a prime and \(s \ge 2\) is an integer.  If \(q\) has at least two distinct prime factors, we have the stronger estimate below, valid also for \(m_q = 1\).
\[
1-\frac{1}{2m_q}\le\Gamma_q<1.
\]
In particular,
\begin{equation}\label{eq:disk-sharp-limits}
	\lim_{q\to\infty}\frac{q\,\operatorname{gap}(E_q)}A=1,\qquad
	\lim_{m_q\to\infty}\frac{q\,\operatorname{gap}(S_q)}{Ah(q)}=1.
\end{equation}
The second limit holds along any sequence satisfying \(m_q \to \infty\). When \(q\) ranges over all integers greater than \(1\),
\[
\liminf_{q\to\infty}\Gamma_q=\frac12,\qquad
\limsup_{q\to\infty}\Gamma_q=1.
\]
\end{proposition}

\begin{proof}
Following the convention of Section \ref{subsec:disk-area}, let \(I = \pi|z|^2\). By \eqref{eq:disk-twist} and \eqref{eq:disk-fixed-twist},
\[
F(z)=e^{2\pi i I/A}z,\qquad
a_F(I)=K(I)-IK'(I)=-\frac{I^2}{2A}.
\]
Hence \(F\) is also real-analytic at the origin. When \(I > 0\), \(F^q(z) = z\) if and only if \(qI/A\) is an integer. In this case, by \eqref{eq:disk-twist-period} we obtain
\[
I = \frac{Ak}{q}, \qquad \operatorname{per}_F(z) = \frac{q}{\gcd(k, q)} \qquad (1 \le k \le q).
\] 
The action function is constant on each concentric circle. The origin and the boundary points are fixed points, with action values \(0\) and \(-A/2\), respectively. For \(0\le k\le q\), write \(v_k=-Ak^2/(2q^2)\). Thus
\[
E_q=P_q=\{v_k:0\le k\le q\}\qquad(q\ge1), \qquad S_q=\{v_k:1\le k<q,\ \gcd(k,q)=1\}\qquad(q\ge2).
\]
By Theorem~\ref{thm:disk-gap} and the range of \(a_F\), \(I_1=I_q=\overline{\Sigma(F)}=[-A/2,0]\). Since
\[
v_{k-1}-v_k=\frac{A}{2q^2}\bigl(k^2-(k-1)^2\bigr)=\frac{A(2k-1)}{2q^2}\qquad(1\le k\le q),
\]
 the largest gap occurs at \(k=q\), which gives \eqref{eq:disk-fixed-gap}.

When \(q \ge 2\), \(v_1 \in S_q\). In particular, \(S_2 = \{v_1\}\), so \(\Gamma_2 = 0\). Let \(q \ge 3\). If \(1 \le k < \ell < q\) and \(k, \ell\) are adjacent in \(Z_q = \{i \in \mathbb{Z} : \gcd(i, q) = 1\}\), write \(k \sim_q \ell\). If the distance between adjacent elements in \(Z_q\) is \(d\), then there are exactly \(d - 1\) consecutive integers between them that do not belong to \(Z_q\). Thus, by the definition of \(C_q(H)\),
\[
h(q) = \max\{b - a : a, b \in Z_q, \, a < b, \, (a, b) \cap Z_q = \varnothing\}.
\]
Here the maximum is taken over all of \(Z_q\). This function is denoted by \(j(q)\) in \cite[p.~1073]{Hagedorn2009}. When computing \(\operatorname{gap}(S_q)\), only the indices in \(Z_q \cap (0, q)\) are taken. This set contains two distinct indices \(1, q - 1\). Since \(v_k\) decreases strictly with \(k\),
\begin{equation}\label{eq:disk-gap-product}
	\Gamma_q
	=\max_{k\sim_q\ell}\frac{q(v_k-v_\ell)}{Ah(q)}
	=\max_{k\sim_q\ell}\frac{\ell-k}{h(q)}\,\frac{k+\ell}{2q}<1.
\end{equation}
The last inequality follows from \(\ell-k\le h(q)\) and \(k+\ell<2q\).

\textbf{Prime powers.}	Let \(q=p^s\), where \(p\) is prime. Then \(Z_q=\mathbb{Z}\setminus p\mathbb{Z}\), so \(h(q)=2\). If \(s=1\) and \(p\ge3\), consecutive indices from \(1\) to \(p-1\) differ by \(1\). The maximum in \eqref{eq:disk-gap-product} is attained at the last pair \((p-2,p-1)\), hence
\[
\Gamma_p=\frac12\,\frac{(p-2)+(p-1)}{2p}=\frac{2p-3}{4p}.
\]
Let \(s \ge 2\), so that \(m_q = p^{s-1} \ge 2\). If \(k \sim_q \ell\), then \(\ell - k \in \{1, 2\}\). When \(\ell - k = 1\), the corresponding ratio is \((k + \ell)/(4q) < 1/2\). The gap is \(2\) if and only if the integer in between is a multiple of \(p\). These adjacent pairs are precisely
\[
(k, \ell) = (jp - 1, jp + 1), \qquad 1 \le j \le m_q - 1.
\]
For these adjacent pairs, the product in \eqref{eq:disk-gap-product} equals
\[
\frac{\ell - k}{h(q)}\frac{k + \ell}{2q} = \frac{(jp - 1) + (jp + 1)}{2q} = \frac{jp}{q} = \frac{j}{m_q}.
\]
Since \((m_q - 1)/m_q \ge 1/2\), the last pair attains the maximum, and hence
\[
\Gamma_{p^s} = \max_{1 \le j \le m_q - 1}\frac{j}{m_q} = 1 - \frac{1}{m_q}.
\]

\textbf{At least two distinct prime factors.} Put \(r=\operatorname{rad}(q)\), and let \(p_1,p_2\) be two distinct prime factors of \(q\). By the Chinese remainder theorem, take \(t\in\mathbb{Z}\) such that \(p_1\mid t\) and \(p_2\mid t+1\). Then \(t,t+1\notin Z_q\), so \(h(q)\ge3\).

For any \(j \in \mathbb{Z}\), we have
\[
jr \notin Z_q, \qquad jr - 1, \, jr + 1 \in Z_q.
\]
Thus the distance between the two adjacent elements straddling \(jr\) is \(2 < h(q)\). Therefore, any adjacent pair realizing \(h(q)\) must lie strictly between two adjacent multiples of \(r\).

Since \(Z_q = Z_r\), translation by \(r\) and reflection about \(r/2\) preserve \(Z_q\) and the adjacency relation. Translate the adjacent pair realizing the maximal gap by an integer multiple of \(r\) into \((0, r)\), and denote it by \((a, b)\). The gap of the reflected pair \((r - b, r - a)\) is still \(h(q)\), and
\[
\max\{a + b, \, (r - b) + (r - a)\} \ge \frac{(a + b) + (2r - a - b)}{2} = r.
\]
Hence we may take \(a + b \ge r\). Translating this pair by \(q - r = (m_q - 1)r\), we obtain
\[
k = q - r + a, \qquad \ell = q - r + b, \qquad k \sim_q \ell, \qquad \ell - k = h(q).
\]
Substituting into \eqref{eq:disk-gap-product} gives
\[
\Gamma_q\ge\frac{k+\ell}{2q}
=1-\frac rq+\frac{a+b}{2q}
\ge1-\frac{r}{2q}
=1-\frac1{2m_q}.
\]
This lower bound is strictly greater than \(1-1/m_q\). Combining this with the prime-power case gives \eqref{eq:disk-normalized-gap} and its equality condition.

\textbf{Limits.}
By \eqref{eq:disk-fixed-gap} and \eqref{eq:disk-normalized-gap}, we have
\[
\frac{q\operatorname{gap}(E_q)}{A} = 1 - \frac{1}{2q}, \qquad 0 < 1 - \Gamma_q \le \frac{1}{m_q} \qquad (m_q \ge 2).
\]
This proves \eqref{eq:disk-sharp-limits}.
 From the two cases above, every composite \(q\) satisfies \(\Gamma_q\ge1/2\). For odd primes \(p\),
\[
\Gamma_p=\frac12-\frac{3}{4p}\longrightarrow\frac12.
\]
Hence \(\liminf_{q\to\infty}\Gamma_q=1/2\). On the other hand, for a fixed prime \(p\),
\[
\frac{p^s\operatorname{gap}(S_{p^s})}{2A}
=\Gamma_{p^s}
=1-\frac{1}{p^{s-1}}\longrightarrow1
\qquad(s\to\infty,\ s\ge2).
\]
Combining this with the upper bound \(\Gamma_q<1\) valid for all \(q\ge2\) gives \(\limsup_{q\to\infty}\Gamma_q=1\).

	\end{proof}

When \(q \ge 3\), \(E_q\) and \(S_q\) are both finite sets containing at least two points. Their maximal gaps are realized by open intervals in \(I_q = I_{m_q} = [-A/2, 0]\) that are disjoint from the respective sets. Fix \(0 < c < 1\) and a prime \(p\). By \eqref{eq:disk-sharp-limits}, when \(q\) and \(s\) are sufficiently large, respectively,
\[
\operatorname{gap}(E_q) > c\frac{A}{q}, \qquad \operatorname{gap}(S_{p^s}) > c\delta_{p^s}.
\]
Multiplying either threshold in \eqref{eq:disk-gap-existence} or \eqref{eq:disk-exact-hit} by \(c\) would make the corresponding open gap a counterexample.
 Thus both thresholds are asymptotically optimal for the same \(F\).

Finally, each \(S_q\) is a finite set, and both endpoints of \(\overline{\Sigma(F)} = [-A/2, 0]\) are realized by fixed points. Taking \(m = 1\) in Corollary~\ref{cor:disk-approx}, by \eqref{eq:disk-approx-intro}, for all sufficiently large integers \(q\) we have
\[
d_{\mathrm{H}}\bigl(E_q, \overline{\Sigma(F)}\bigr) \le d_{\mathrm{H}}\bigl(S_q, \overline{\Sigma(F)}\bigr) \le \delta_q \to 0 \qquad (q \to \infty).
\]

\vspace{2em} 
\noindent\textbf{Acknowledgements.} 
In the preparation of this work, AI tools were used to assist with language editing and manuscript proofreading. Specifically, AI was used to correct grammatical errors, refine sentence structure, and improve overall language fluency. After using these tools, the authors reviewed and revised the content as necessary, and they take full responsibility for the final version of the publication.

\bibliographystyle{abbrv}
	\bibliography{Disk}

	\end{document}